%% file: stabilityHigherP.tex
\documentclass[11pt,reqno]{NumPDEsArticle}

\usepackage[utf8]{inputenc}
\usepackage[T1]{fontenc}
\usepackage[english]{babel}

\RequirePackage[capitalize,nameinlink]{cleveref}[0.19]

\crefname{section}{section}{sections}
\crefname{subsection}{subsection}{subsections}
\Crefname{section}{Section}{Sections}
\Crefname{subsection}{Subsection}{Subsections}
\crefname{appendix}{Appendix}{Appendices}
\Crefname{figure}{Figure}{Figures}

\crefformat{equation}{\textup{#2(#1)#3}}
\crefrangeformat{equation}{\textup{#3(#1)#4--#5(#2)#6}}
\crefmultiformat{equation}{\textup{#2(#1)#3}}{ and \textup{#2(#1)#3}}
{, \textup{#2(#1)#3}}{, and \textup{#2(#1)#3}}
\crefrangemultiformat{equation}{\textup{#3(#1)#4--#5(#2)#6}}
{ and \textup{#3(#1)#4--#5(#2)#6}}{, \textup{#3(#1)#4--#5(#2)#6}}{, and \textup{#3(#1)#4--#5(#2)#6}}
\Crefformat{equation}{#2Equation~\textup{(#1)}#3}
\Crefrangeformat{equation}{Equations~\textup{#3(#1)#4--#5(#2)#6}}
\Crefmultiformat{equation}{Equations~\textup{#2(#1)#3}}{ and \textup{#2(#1)#3}}
{, \textup{#2(#1)#3}}{, and \textup{#2(#1)#3}}
\Crefrangemultiformat{equation}{Equations~\textup{#3(#1)#4--#5(#2)#6}}
{ and \textup{#3(#1)#4--#5(#2)#6}}{, \textup{#3(#1)#4--#5(#2)#6}}{, and \textup{#3(#1)#4--#5(#2)#6}}

\crefformat{enumi}{\textup{#2#1#3}}
\crefrangeformat{enumi}{\textup{#3#1#4--#5#2#6}}
\crefmultiformat{enumi}{\textup{#2#1#3}}{ and \textup{#2#1#3}}
{, \textup{#2#1#3}}{, and \textup{#2#1#3}}
\crefrangemultiformat{enumi}{\textup{#3#1#4--#5#2#6}}%
{ and \textup{#3#1#4--#5#2#6}}{, \textup{#3#1#4--#5#2#6}}{, and \textup{#3#1#4--#5#2#6}}

\crefdefaultlabelformat{#2\textup{#1}#3}

\AddToHook{env/lemma/begin}{\crefalias{theorem}{lemma}}
\AddToHook{env/corollary/begin}{\crefalias{theorem}{corollary}}
\AddToHook{env/proposition/begin}{\crefalias{theorem}{proposition}}
\AddToHook{env/definition/begin}{\crefalias{theorem}{definition}}
\AddToHook{env/remark/begin}{\crefalias{theorem}{remark}}
\AddToHook{env/example/begin}{\crefalias{theorem}{example}}

\usepackage{csquotes}
\usepackage{enumitem}
\usepackage{amsmath,amssymb}
\usepackage{orcidlink}
\usepackage[dvipsnames]{xcolor}

\usepackage[basicdelimiters]{NumPDEsMacros}
\usepackage{NumPDEsPlot}
\usepackage{LietzMacros}

\makeatletter
\renewcommand{\eqreff}{\@ifstar\@eqreffstar\@eqreff}
\def\@eqreff#1#2{\stackrel{\cref{#1}}{#2}}
\def\@eqreffstar#1#2{\stackrel{\mathclap{\cref{#1}}}{#2}}
\makeatother

\newlength{\indicatorWidth}
\newlength{\meshWidth}
\newlength{\convergenceWidth}
\title{Stability of residual-based error estimators\texorpdfstring{\\}{ }for quasilinear PDEs beyond lowest-order FEM}

\author{Philipp Bringmann~\orcidlink{0000-0002-4546-5165}}
\author{Christoph Lietz~\orcidlink{0009-0005-1857-0954}}
\author{Dirk Praetorius~\orcidlink{0000-0002-1977-9830}}
\address{TU Wien, Institute of Analysis and Scientific Computing, Wiedner Hauptstrasse 8--10, 1040 Vienna, Austria}
\email{philipp.bringmann@asc.tuwien.ac.at}
\email{christoph.lietz@asc.tuwien.ac.at \quad {\normalfont{(corresponding author)}}}
\email{dirk.praetorius@asc.tuwien.ac.at}



\thanks{%
  This research was funded by the Austrian Science Fund (FWF)
  [\href{https://www.fwf.ac.at/en/research-radar/10.55776/PAT3699424}{PAT3699424} and \href{https://www.fwf.ac.at/en/research-radar/10.55776/PAT3446525}{PAT3446525}].
  Additionally, Christoph Lietz is supported by the \href{https://www.vsmath.at}{Vienna School of Mathematics}.
  For open access purposes, the authors have applied a CC BY public copyright license to any author accepted manuscript version arising from this submission.
}

\begin{document}
\maketitle
\begin{abstract}
  We prove stability of residual-based error estimators for quasilinear PDEs with gradient-dependent nonlinearities using conforming Lagrange finite elements of arbitrary polynomial degree.
  This removes the persistent restriction to lowest-order finite elements in the existing stability results for such problems.
  Our result holds for a class of globally Lipschitz continuous flux functions that are bounded perturbations of a linear flux and satisfy a second-derivative decay condition.
  This result allows the generalization of the convergence analysis for adaptive finite element methods to higher-order discretizations of strongly monotone problems within this class.
  Numerical experiments illustrate the theoretical findings.
\end{abstract}
\section{Introduction}
\subsection{Motivation}
Stability of error estimators is a fundamental property in the \textsl{a~posteriori} error analysis of finite element methods.
In a simplified form, the stability property is the Lipschitz continuity of the error estimator $\eta_H$ and reads
\begin{equation*}
  \abs{\eta_H(v_H) - \eta_H(w_H)} \leq C \, \norm{\nabla (v_H - w_H)}_{L^2(\Omega)}
  \quad\text{for all discrete functions $v_H$ and $w_H$.}
\end{equation*}
A first important consequence is that this enables the application of the estimator to inexact discrete solutions, e.g., from iterative algebraic solvers or from the iterative linearization of nonlinear problems.
The difference to the estimator value for the exact discrete solution can be controlled by the inexact solution error.
In this form, the estimate entered the convergence analysis of adaptive finite element methods (AFEMs) in~\cite[eq.~(6.6)]{BDD04} and~\cite[Proposition~4.6]{Ste07} to control the estimator value for inexact algebraic solutions.

In general, estimator stability is a key ingredient in the quasi-optimality analysis of AFEMs.
The proof of the estimator reduction in~\cite[Corollary~3.4]{CKNS08} introduced the stability of the estimator values on non-refined simplices $\UU_H \subseteq \TT_H \cap \TT_h$ for two nested meshes $\TT_H$ and $\TT_h$:
\begin{equation}\label{eq:abstractStab}
  \abs{ \eta_h(\UU_H, v_h) - \eta_H(\UU_H, v_H) } \leq C \, \norm{\nabla (v_h - v_H)}_{L^2(\Omega)}
  \quad\text{for all discrete functions $v_H$ and $v_h$.}
\end{equation}
This property was then persistently used in the convergence analysis with rates for AFEMs and it was formalized as assumption~(A1) in the axioms of adaptivity~\cite{CFPP14}.

For quasilinear partial differential equations (PDEs) with a scalar gradient-dependent diffusion coefficient in~\cite{GMZ12}, the proof of the estimator reduction follows the same route as in the linear case in~\cite{CKNS08}.
The use of lowest-order finite elements in~\cite{GMZ12} ensures that the discrete gradient is constant on simplices and thus avoids the higher derivatives of the nonlinearity that would arise from the dependence of the gradient on $x$.
Further references on quasi-optimality for nonlinear AFEMs include~\cite{BDK12} for the $p$-Laplacian,~\cite{HMYZZ12} for the Poisson--Boltzmann equation, and~\cite{FFP14} for general strongly monotone second-order PDEs.
All these works consider lowest-order discretizations.
However, for semilinearities that depend only on the solution itself, the stability can be established for arbitrary polynomial degree, even in the case of locally Lipschitz nonlinearities~\cite{BBIMP22}.
To the best of the authors' knowledge, no stability estimate for residual-based error estimators for quasilinear PDEs with gradient-dependent nonlinearities and higher-order finite elements has been established so far.
This paper fills this gap and provides a rigorous proof of the stability estimate~\cref{eq:abstractStab} for arbitrary polynomial degree in any space dimension for a class of globally Lipschitz flux functions that are bounded perturbations of a linear flux.
We then apply this result to generalize convergence results with rates for AFEMs for quasilinear PDEs including strongly monotone flux functions from this class.
\subsection{Estimator stability for quasilinear PDEs}
Given a bounded polyhedral Lipschitz domain $\Omega \subset \R^d$ in arbitrary dimension $d \in \N$, right-hand side functions $f \in L^2(\Omega)$ and $\vec f \in [L^2(\Omega)]^d$, and a Lipschitz continuous nonlinear flux function $\vec A \colon \R^d \to \R^d$, we consider the quasilinear PDE
\begin{equation}\label{eq:PDE}
  -\div \bigl(\vec{A}(\nabla{u^\star})\bigr) = f - \div \vec{f}
  \;\:\text{in }\Omega\quad\text{ subject to }\quad
  u^\star = 0\;\:\text{on }\partial\Omega.
\end{equation}
The discretization of this problem employs a conforming simplicial triangulation $\TT_H$ of $\Omega$ and the associated
Lagrange finite element space of fixed polynomial degree $p \in \N$ given by
\begin{equation}\label{eq:femspace}
  \XX_H^{p} \coloneqq \set{v_H\in H_0^1(\Omega) \given \forall T\in\TT_H\colon v_H\vert_T
    \text{ is a polynomial of total degree $\leq p$}}\subset H_0^1(\Omega).
\end{equation}
The established \textsl{a~posteriori} error analysis~\cite{AO00,Ver13} leads to a residual-based estimator
\begin{subequations}\label{eq:overallEstimator}
  \begin{equation}\label{eq:estimator}
    \eta_H(T,v_H)^2 \coloneqq h_T^2\norm{R_H(v_H)}_{L^2(T)}^2
    +h_T\norm{J_H(v_H)}_{L^2(\partial T\cap\Omega)}^2
    \quad\text{for all $T\in\TT_H$ and $v_H\in\XX_H^p$},
  \end{equation}
  which consists of the local mesh size $h_T\coloneqq\abs{T}^{1/d}$, a volume residual $R_H(v_H)$, and a jump residual $J_H(v_H)$.
  Here, $\abs{\cdot}$ denotes the $d$-dimensional Lebesgue measure, and in the following it may also denote, depending on the context, the $(d-1)$-dimensional surface measure, the Euclidean norm of a vector, or the absolute value of a scalar.
  For any discrete function $v_H\in\XX_H^p$, a simplex $T\in\TT_H$, and an interior face $E=T^+\cap T^-$ shared by two simplices $T^+, T^-\in\TT_H$ with outward unit normal $\vec{n}_E^\pm$, the two residuals read
  \begin{align}
    \label{eq:defElementRes}
    R_H(v_H)\vert_T & \coloneqq f\vert_T-\div(\vec{f}\vert_T)+\div\bigl(\vec{A}(\nabla v_H\vert_T)\bigr), \\ \label{def:jumps} J_H(v_H)\vert_E&\coloneqq \bigl[\vec{A}(\nabla v_H)\vert_{T^+}-\vec{f}\vert_{T^+}\bigr]\cdot \vec{n}_E^+ +\bigl[\vec{A}(\nabla v_H)\vert_{T^-}-\vec{f}\vert_{T^-}\bigr]\cdot \vec{n}_E^-.
  \end{align}
  To ensure well-definedness of both contributions, we assume that $\div(\vec{f}\vert_T)\in L^2(T)$ and $((\vec{f}\vert_T)\cdot\vec{n}_{\partial T})\vert_{\partial T}\in L^2(\partial T)$ in the sense of normal traces for all simplices \(T \in \TT_0\) of some initial triangulation \(\TT_0\) and that $\TT_H$ resolves $\TT_0$.
  For brevity, we employ the usual abbreviations
  \begin{equation}\label{eq:estimatorNotation}
    \eta_H(\UU_H,v_H)\coloneqq\biggl(\sum_{T\in\UU_H}\eta_H(T,v_H)^2\biggr)^{1/2}
    \;\text{for all $\UU_H\subseteq\TT_H$}
    \quad\text{and}\quad
    \eta_H(v_H)\coloneqq\eta_H(\TT_H,v_H).
  \end{equation}
\end{subequations}
The reader is referred to \cref{subsec:NVB_discretization} below for further details on the weak formulation of~\cref{eq:PDE} and its Galerkin discretization.

The stability analysis departs with reverse triangle inequalities in $\R^{\#\UU_H}$ and $\R^2$ to establish
\begin{align*}
   & \abs{\eta_h(\UU_H, v_h)-\eta_H(\UU_H,v_H)}^2
  \leq\sum_{T\in\UU_H}\abs{\eta_h(T, v_h)-\eta_H(T,v_H)}^2
  \\
   & \leq\sum_{T\in\UU_H}\Bigl(h_T^2\abs[\big]{\norm{R_h(v_h)}_{L^2(T)}-\norm{R_H(v_H)}_{L^2(T)}}^2
  + h_T\abs[\big]{\norm{J_h(v_h)}_{L^2(\partial T\cap\Omega)} - \norm{J_H(v_H)}_{L^2(\partial T\cap\Omega)}}^2\Bigr).
\end{align*}
The established proofs in~\cite[Proposition~3.3]{CKNS08} and~\cite[section~3.3]{GMZ12} apply another reverse triangle inequality in the $L^2$ spaces of both contributions and arrive at
\begin{equation}\label{eq:estimateCrude}
  \begin{aligned}
     & \abs{\eta_h(\UU_H, v_h)-\eta_H(\UU_H,v_H)}^2
    \\
     & \qquad\leq\sum_{T\in\UU_H}\Bigl(h_T^2\norm{R_h(v_h)-R_H(v_H)}_{L^2(T)}^2+h_T\norm{J_h(v_h)-J_H(v_H)}_{L^2(\partial T\cap\Omega)}^2\Bigr).
  \end{aligned}
\end{equation}
The treatment of the jump residual in~\cite[Lemma~3.2]{GMZ12} can be extended to arbitrary polynomial degree using the Lipschitz continuity of $\vec{A}$ and an inverse trace inequality; see~\cref{lem:jumpStability} below for the precise statement and proof.
The difficulty arises in the volume residual term
\begin{equation}\label{eq:volumeResidualRewritten}
  h_T\norm{R_h(v_h)-R_H(v_H)}_{L^2(T)}=h_T\norm{\div(\vec{A}(\nabla v_h)-\vec{A}(\nabla v_H))}_{L^2(T)}.
\end{equation}
Garau, Morin, and Zuppa note in~\cite[Remark~6.2]{GMZ12} that the estimate of this term is the only step in their convergence and quasi-optimality analysis that needs lowest-order finite elements.
While the divergence of piecewise constant fluxes $\vec{A}(\nabla v_H)$ simply vanishes on each simplex $T\in\TT_H$, the application of general nonlinear $\vec{A}$ to piecewise polynomial gradients $\nabla v_H$ introduces a non-affine dependence on the spatial variable $x\in T$ for polynomial degrees $p\geq2$.
Bounding the term~\cref{eq:volumeResidualRewritten} by an inverse-type estimate is actually infeasible in this case.
Indeed, we prove in \cref{subsec:inverseFalse} below that the estimate
\begin{equation}\label{eq:falseInverseEstimate}
  h_T\norm{\div(\vec{A}(\nabla v_h)-\vec{A}(\nabla v_H))}_{L^2(T)}\leq C\,\norm{\nabla(v_h-v_H)}_{L^2(\Omega)}
\end{equation}
\emph{cannot} hold with a fixed constant $C>0$ for arbitrary discrete functions $v_H$ and $v_h$ (note that we even allow the global norm $\norm{\nabla(v_h-v_H)}_{L^2(\Omega)}$ on the right-hand side).
This negative result covers flux functions with a scalar gradient-dependent diffusion coefficient as considered in~\cite{GMZ12}.

As a consequence, we can conclude that the reverse triangle inequality in~\cref{eq:estimateCrude} was too crude.
We remedy this by directly establishing the weaker estimate
\begin{equation}\label{eq:keyEstimate}
  h_T\abs[\big]{\norm{R_h(v_h)}_{L^2(T)}-\norm{R_H(v_H)}_{L^2(T)}}
  \leq C\,\norm{\nabla(v_h-v_H)}_{L^2(T)}
  \quad\text{for some $C>0$},
\end{equation}
which still allows us to conclude~\cref{eq:abstractStab} but avoids the infeasible step~\cref{eq:falseInverseEstimate}.
The verification of~\cref{eq:keyEstimate} is the core technical challenge of the stability proof.
\subsection{Main result}
The main result of this work applies to any shape-regular family $\T$ of conforming simplicial triangulations of $\Omega$, i.e., we assume that
\begin{equation}\label{eq:shapeRegular}
  \gamma\coloneqq\sup_{\TT_H\in\T}\max_{T\in\TT_H}\max_{\substack{T'\in\TT_H\\ T'\cap T\neq\emptyset}}\frac{\diam(T)}{\abs{T'}^{1/d}}<+\infty.
\end{equation}
The triangulations need not be generated by a specific refinement strategy, but every triangulation needs to resolve $\TT_0$ so that the assumed piecewise regularity of the data $\vec f$ in~\cref{eq:PDE} ensures well-definedness of the error estimator~\cref{eq:overallEstimator}.
Precisely, we assume that every simplex $T\in\TT_H\in\T$ is contained in a simplex $T\subseteq T_0\in\TT_0\in\T$.
Then, the following stability result holds.
\begin{theorem}[stability of the residual-based error estimator]\label{thm:stab}
  Let $p\in\N$ be an arbitrary polynomial degree.
  Suppose that the flux function $\vec{A}$ in~\cref{eq:PDE} satisfies the following assumptions:
  \begin{enumerate}[
      font=\upshape,
      label=(D\arabic*),
    ]
    \item\label{D1}
      \emph{Regularity.}
      $\vec{A}\in [C^2(\R^{d})]^{d}$.
    \item\label{D2}
      \emph{Bounded perturbation of a linear flux.}
      There exists a symmetric positive definite matrix $\vec{B}\in\R_{\textnormal{sym}}^{d\times d}$ and $\const{C}{pert}>0$ such that
      \begin{equation*}
        \abs{\vec{A}(\xi)-\vec{B}\xi}\leq \const{C}{pert}
        \quad\text{for all $\xi\in\R^{d}$}.
      \end{equation*}
    \item\label{D3}
      \emph{Second-derivative decay.}
      There exists $\const{C}{dec}>0$ such that the derivative $\Diff_\xi^2\vec A(\xi)[\chi]\in\R^{d\times d}$ of the Jacobian $\Diff_\xi\vec A$ at $\xi$ in direction $\chi$ satisfies, with the Frobenius norm $\abs{\cdot}_{\textnormal{F}}$,
      \begin{equation*}
        \abs{\Diff_\xi^2\vec A(\xi)[\chi]}_{\textnormal{F}}
        \leq\frac{\const{C}{dec}\abs{\chi}}{(1+\abs{\xi})^2}
        \quad\text{for all $\xi,\chi\in\R^{d}$}.
      \end{equation*}
  \end{enumerate}
  Suppose that $f\in L^2(\Omega)$ and $\vec f\in[L^2(\Omega)]^d$ satisfy $f\vert_T-\div(\vec f\vert_T)\in L^{\max\{2,d\}}(T)$ and $((\vec{f}\vert_T)\cdot\vec{n}_{\partial T})\vert_{\partial T}\in L^2(\partial T)$ in the sense of normal traces for all $T\in\TT_0$.
  Then, there exists a constant $\Cstab>0$ such that, for any two triangulations $\TT_H,\TT_h\in\T$ and any set $\UU_H\subseteq\TT_H\cap\TT_h$ of common simplices, the residual-based error estimator from~\cref{eq:overallEstimator} satisfies
  \begin{equation}\label{eq:stab}
    \abs{\eta_h(\UU_H, v_h)-\eta_H(\UU_H,v_H)}\leq\Cstab\,\norm{\nabla(v_h-v_H)}_{L^2(\Omega)}
    \quad\text{for all $v_H\in\XX_H^{p}$ and $v_h\in\XX_h^{p}$}.
  \end{equation}
  The constant $\Cstab$ depends only on the uniform shape regularity constant~$\gamma$ from~\cref{eq:shapeRegular}, the dimension~$d$, the polynomial degree~$p$, the data $f$ and $\vec{f}$, the matrix $\vec{B}$ from~\cref{D2}, and the constants $\const{C}{pert}$ and $\const{C}{dec}$ from~\crefrange{D2}{D3}.
  For $d=1$, it additionally depends on the length $\abs{\Omega}$.
\end{theorem}
The assumptions~\crefrange{D1}{D3} are satisfied by many flux functions from the literature, e.g., in electromagnetism and biomedical engineering.
Several examples of admissible flux functions~$\vec{A}$ are presented in \cref{subsec:examplesA} below.
In~\crefrange{subsec:NVB_discretization}{subsec:AFEM} below, we recall the convergence analysis of AFEMs for strongly monotone quasilinear PDEs and use~\cref{thm:stab} to verify the missing axiom~(A1) of~\cite{CFPP14} for higher-order discretizations.
This allows us to establish in \cref{subsec:AFEM} below the first rigorous proof of convergence with rates of an AFEM with conforming Lagrange elements of arbitrary fixed polynomial degree for the quasilinear PDE~\cref{eq:PDE}.
More generally, the verification of~(A1) extends the available results~\cite{GMZ12,GHPS18,GHPS21,HPW21,HPSV21,BFMPS25,BGLP27} from lowest-order to higher-order finite elements.
Notably, thanks to the recent quasi-orthogonality result~\cite{FN26} (see~\cref{subsec:axioms} below), the convergence analysis of~\cite{GHPS21,BFMPS25} presented in \cref{subsec:AFEM} below does not even require an energy structure and thus generalizes to a much larger problem class.
\subsection{Outline}
\Cref{sec:prelim} recalls inverse and inverse trace inequalities and establishes bounds for weighted Hessian integrals.
\Cref{sec:stab} is devoted to the stability analysis and constructs a counterexample to the inverse-type estimate~\cref{eq:falseInverseEstimate} in~\cref{subsec:inverseFalse}.
The main proof of~\cref{eq:keyEstimate} follows in~\cref{subsec:localVol}.
\Cref{subsec:localJump} establishes a local stability estimate for the jump residual
and \cref{subsec:proofMain} combines the two estimates to prove~\cref{thm:stab}.
\Cref{sec:applications} presents examples of admissible nonlinear flux
functions, recalls the Galerkin discretization of strongly monotone quasilinear PDEs, asserts the axioms of adaptivity, and extends the available convergence analysis with rates of~\cite{GHPS21,BFMPS25} for an AFEM with contractive solver to higher-order discretizations.
The paper concludes with numerical experiments in \cref{sec:numerics}.
\section{Preliminaries}\label{sec:prelim}
\subsection{Inverse and inverse trace inequalities}
The proof of \cref{thm:stab} requires standard inverse and inverse trace inequalities.
For the sake of explicit constants, we recall them here.
For $\omega\subseteq\R^d$, we write $\PP^p(\omega)$ for the space of polynomials on $\omega$ of total degree at most $p$.
Let $T\in\TT_H$ with $\TT_H\in\T$.
Then, there exist constants $\const{C}{inv,2}, \const*{C}{\textnormal{inv},\infty}>0$ such that, for all $v_H\in\PP^p(T)$,
\begin{subequations}\label{eq:inverse}
  \begin{align}
    \norm{\nabla v_H}_{L^2(T)}
     & \leq\const{C}{inv,2}\,h_T^{-1}\,\norm{v_H}_{L^2(T)},
    \label{eq:inverseGradient}
    \\
    \norm{v_H}_{L^\infty(T)}
     & \leq\const*{C}{\textnormal{inv},\infty}\,h_T^{-d/2}\,\norm{v_H}_{L^2(T)};
    \label{eq:inverseInfinity}
  \end{align}
\end{subequations}
see, e.g.,~\cite[Lemma~12.1]{EG21a}.
The constant $\const*{C}{\textnormal{inv},\infty}$ depends only on the dimension~$d$ and the polynomial degree~$p$, while $\const{C}{inv,2}$ additionally depends on the uniform shape regularity constant~$\gamma$ from~\cref{eq:shapeRegular}.
Explicit and sharp estimates of the constants in terms of $d$ and $p$ are available in particular cases; see, e.g.,~\cite[section~12.1]{EG21a} and the references therein.
For instance, for $d=2$,~\cite[Theorem~4.76]{Sch98} shows that the optimal constants in~\cref{eq:inverse} satisfy $\const{C}{inv,2}\leq C[\gamma] p^2$ and $\const*{C}{\textnormal{inv},\infty}\leq Cp^2$, where $C[\gamma]>0$ depends only on $\gamma$ and $C>0$ is uniform.

Moreover, for a simplex $T\subset\R^d$ and a $(d-1)$-dimensional face $E$ of $T$, the explicit inverse trace inequality of~\cite{WH03} (see also~\cite[Lemma~12.10]{EG21a}) reads
\begin{equation}\label{eq:inverseTrace}
  \norm{v_H}_{L^2(E)}
  \leq\bigl((p+1)(p+d)d^{-1}\bigr)^{1/2}\,\frac{\abs{E}^{1/2}}{\abs{T}^{1/2}}\,\norm{v_H}_{L^2(T)}
  \quad\text{for all $v_H\in\PP^p(T)$}.
\end{equation}
We note that this inequality also holds for $p=0$ with equality.
\subsection{Scaling of weighted Hessian integrals for polynomials}
This subsection establishes bounds for weighted Hessian integrals that will arise in the proof of~\cref{eq:keyEstimate}.
The matrix space $\R^{d\times d}$ is equipped with the Frobenius inner product \enquote{$:$} and the induced Frobenius norm $\abs{\cdot}_{\textnormal{F}}$.
\begin{lemma}\label{lem:hessian}
  Let $p\in\N$ be an arbitrary polynomial degree.
  Let $\TT_H\in\T$ and $T\in\TT_H$.
  Then, there exist constants $\const{C}{Hess,1}, \const{C}{Hess,2}\geq 0$ such that, for all $v_H\in\PP^p(T)$,
  \begin{subequations}\label{eq:geometric}
    \begin{align}
      \int_T\frac{\abs{\Diff^2v_H}_{\textnormal{F}}}{\bigl(1+\abs{\nabla v_H}\bigr)^2}\d{x}
       & \leq \const{C}{Hess,1}\,h_T^{d-1},\label{eq:geometric1} \\
      \int_T\frac{\abs{\Diff^2v_H}_{\textnormal{F}}^2}{\bigl(1+\abs{\nabla v_H}\bigr)^3}\d{x}
       & \leq \const{C}{Hess,2}\,h_T^{d-2}
      \bigl(1+\const*{C}{\textnormal{inv},\infty}\,h_T^{1-d/2}
      \norm{\Delta v_H}_{L^2(T)}\bigr).\label{eq:geometric2}
    \end{align}
  \end{subequations}
  The constants $\const{C}{Hess,1}, \const{C}{Hess,2}$ depend only on the uniform shape regularity constant~$\gamma$ from~\cref{eq:shapeRegular}, the dimension~$d$, and the polynomial degree~$p$.
\end{lemma}
The proof of~\cref{lem:hessian} relies on the fact that $v_H$ is a polynomial and requires a bound on the number of solutions of a polynomial system.
To this end, we recall the following version of Bézout's theorem from algebraic geometry, which generalizes the fundamental theorem of~algebra.
\begin{lemma}[Bézout~{\cite[p.~51, Theorem of Bézout (Version~3)]{Mor09}}]\label{lem:bezout}
  Let $m,k\in\N$ and let $q_1,\dots,q_m\colon\C^m\to\C$ be polynomials of total degree at most $k$.
  Then, the polynomial system
  \begin{equation}\label{eq:polynomialSystem}
    q_1(z_1, \dots, z_m)=0, \quad
    q_2(z_1, \dots, z_m)=0, \quad
    \dots, \quad
    q_m(z_1, \dots, z_m)=0
  \end{equation}
  has at most $k^m$ geometrically isolated solutions in $\C^m$, where a solution $z=(z_1, \dots,z_m)\in\C^m$ of~\cref{eq:polynomialSystem} is called geometrically isolated if there exists an open neighborhood $V\subseteq\C^m$ of $z$ such that $V$ contains no other solution.\qed
\end{lemma}
\begin{proof}[Proof of \cref{lem:hessian}]
  If $v_H\in\PP^1(T)$, then $\Diff^2v_H=0$ and
  the estimates~\cref{eq:geometric} are trivial.
  Without loss of generality, we thus suppose that $p\geq2$.
  The proof proceeds in four steps.

  \emph{Step 1 (change-of-variables formula).}
  Let $m\in\N$, $U\subseteq\R^m$ be open, $F\colon U\to\R^m$ continuously differentiable, and $\omega\colon\R^m\to[0,+\infty)$ measurable.
  Recall the change-of-variables formula for non-injective maps (see, e.g.,~\cite[Theorem~F.1]{Tay06}), which states that
  \begin{equation}\label{eq:changeOfVariables}
    \int_U\omega(F(x))\abs{\det \Diff F(x)}\d{x}
    =\int_{\R^m}\omega(r)\,\#\set{x\in U\given F(x)=r}\d{r},
  \end{equation}
  where $\#S\in\N_0\cup\{+\infty\}$ denotes the cardinality of a set $S$.

  \emph{Step 2 (proof of~\cref{eq:geometric} for $d=1$).}
  Let $w_H\in\PP^q(I)$ be a polynomial of some degree $q\in\N$ on an interval $I\subseteq\R$.
  The change-of-variables formula~\cref{eq:changeOfVariables} applied to $U=\interior(I)$, $F=w_H$, $\det\Diff F=w_H'$, and $\omega(r)=(1+\abs{r})^{-a}$ for any $a>1$ shows that
  \begin{equation*}
    \int_{I}
    \frac{\abs{w_H'}}
    {\bigl(1+\abs{w_H}\bigr)^a}
    \d{x}
    \eqreff{eq:changeOfVariables}{=}
    \int_{\R}\frac{\#\set{x\in I\given w_H(x)=r}}{(1+\abs{r})^a}\d{r}.
  \end{equation*}
  If $w_H\equiv c$ for some $c\in\R$, then $w_H(x)=r$ has no solution $x\in I$ for $r\in\R\setminus\{c\}$.
  Otherwise, there exist at most $q$ solutions by the fundamental theorem of algebra.
  Hence,
  \begin{equation*}
    \#\set{x\in I\given w_H(x)=r}
    \leq q
    \quad\text{for almost all $r\in\R$}.
  \end{equation*}
  The combination of the previous two displayed formulas proves that, for all $a>1$, all $q\in\N$, all intervals $I\subseteq\R$, and all scalar polynomials $w_H\in\PP^q(I)$,
  \begin{equation}\label{eq:1DHessian}
    \int_{I}
    \frac{\abs{w_H'}}
    {\bigl(1+\abs{w_H}\bigr)^a}\d{x}
    \leq\int_{\R}\frac{q}{(1+\abs{r})^a}\d{r}
    =\frac{2q}{a-1}.
  \end{equation}
  For $d=1$, the estimate~\cref{eq:1DHessian} with $I=T$, $q=p-1$, $w_H=v_H'$, and $a=2$ proves~\cref{eq:geometric1} with $\const{C}{Hess,1}=2(p-1)$.
  Moreover, the same estimate with $a=3$ instead of $a=2$ shows that
  \begin{equation*}
    \int_T\frac{\abs{v_H''}^2}{(1+\abs{v_H'})^3}\d{x}
    \leq\norm{v_H''}_{L^\infty(T)}\int_T\frac{\abs{v_H''}}{(1+\abs{v_H'})^3}\d{x}
    \eqreff{eq:1DHessian}{\leq} (p-1)\norm{v_H''}_{L^\infty(T)}.
  \end{equation*}
  Together with the inverse inequality~\cref{eq:inverseInfinity}, this proves~\cref{eq:geometric2} for $d=1$ with $\const{C}{Hess,2}=p-1$.

  \emph{Step 3 (proof of~\cref{eq:geometric1} for $d\geq 2$).}
  Let $P_1\colon\R^{d}\to\R^{d-1}, (x_1, \dots, x_d)\mapsto (x_2, \dots, x_d)$ denote the projection onto the last $d-1$ coordinates and, for all $y\in P_1(T)$, define $T_y\coloneqq\set{x_1\in\R\given(x_1,y)\in\interior(T)}$.
  For $j\in\{1, \dots, d\}$ and $a>1$, $\abs{\partial_jv_H}\leq\abs{\nabla v_H}$ and Fubini's theorem give
  \begin{equation*}
    \int_T\frac{\abs{\partial_{1j}v_H}}{\bigl(1+\abs{\nabla v_H}\bigr)^a}\d{x}
    \leq\int_T\frac{\abs{\partial_{1j}v_H}}{\bigl(1+\abs{\partial_jv_H}\bigr)^a}\d{x}
    =\int_{P_1(T)}\int_{T_y}
    \frac{\abs{\partial_{1j}v_H(x_1,y)}}
    {\bigl(1+\abs{\partial_jv_H(x_1,y)}\bigr)^a}
    \d{x_1}\d{y}.
  \end{equation*}
  For all $y\in P_1(T)$, the map $x_1\mapsto\partial_jv_H(x_1,y)$ is a univariate polynomial of degree $p-1$.
  Hence, the estimate~\cref{eq:1DHessian} applied to $q=p-1$, $I=T_y$, $w_H=\partial_jv_H(\cdot,y)$, and $w_H'=\partial_{1j}v_H(\cdot,y)$ implies
  \begin{equation*}
    \int_{T_y}
    \frac{\abs{\partial_{1j}v_H(x_1,y)}}
    {\bigl(1+\abs{\partial_jv_H(x_1,y)}\bigr)^a}
    \d{x_1}
    \eqreff{eq:1DHessian}{\leq}\frac{2(p-1)}{a-1}
    \quad\text{for all $y\in P_1(T)$}.
  \end{equation*}
  The combination of the previous two displayed formulas and $\abs{P_1(T)}\leq\diam(T)^{d-1}$ yields
  \begin{equation*}
    \int_T\frac{\abs{\partial_{1j}v_H}}{\bigl(1+\abs{\nabla v_H}\bigr)^a}\d{x}
    \leq\int_{P_1(T)}\frac{2(p-1)}{a-1}\d{y}
    \leq\frac{2(p-1)}{a-1}\diam(T)^{d-1}.
  \end{equation*}
  The analogous argument with $P_i$ replacing $P_1$ gives the estimate
  \begin{equation}\label{eq:geometric:step2}
    \int_T\frac{\abs{\partial_{ij}v_H}}{\bigl(1+\abs{\nabla v_H}\bigr)^a}\d{x}
    \leq\frac{2(p-1)}{a-1}\diam(T)^{d-1}
    \quad\text{for all $1\leq i,j\leq d$ and all $a>1$}.
  \end{equation}
  The symmetry of the Hessian $\Diff^2v_H$ and the inequality
  $(\sum_i b_i^2)^{1/2}\leq\sum_i\abs{b_i}$ establish that
  \begin{equation*}
    \abs{\Diff^2v_H}_{\textnormal{F}}
    =
    \biggl(
    \sum_{i=1}^d\abs{\partial_{ii}v_H}^2
    +2\sum_{1\leq i<j\leq d}\abs{\partial_{ij}v_H}^2
    \biggr)^{1/2}
    \leq
    \sum_{i=1}^d\abs{\partial_{ii}v_H}
    +\sqrt{2}\sum_{1\leq i<j\leq d}\abs{\partial_{ij}v_H},
  \end{equation*}
  where the first sum contains $d$ summands and the second $d(d-1)/2$.
  The application of~\cref{eq:geometric:step2} for $a=2$ to each summand together with $\diam(T)\leq\gamma h_T$ concludes the proof of~\cref{eq:geometric1} with constant $\const{C}{Hess,1}\coloneqq \bigl(2d+\sqrt{2}d(d-1)\bigr)(p-1)\gamma^{d-1}$.

  \emph{Step 4 (proof of~\cref{eq:geometric2} for $d\geq 2$).}
  Let $P_{12}\colon\R^{d}\to\R^{d-2}, (x_1, \dots, x_d)\mapsto (x_3, \dots, x_d)$ denote the projection onto the last $d-2$ coordinates and, for all $y\in P_{12}(T)$, define the slice $T_y\coloneqq\set{s\in\R^2\given(s,y)\in\interior(T)}$.
  For all $y\in P_{12}(T)$ and $s\in T_y$, define $G_y(s)\coloneqq(\partial_1v_H(s,y),\partial_2v_H(s,y))$.
  Then, $\det\Diff_s G_y(s)=\partial_{11}v_H(s,y)\partial_{22}v_H(s,y)-(\partial_{12}v_H(s,y))^2$.
  For $d=2$, we interpret $\R^0=\{0\}$ with measure $\vert\{0\}\vert=1$ so that $P_{12}(T)=\{0\}$, $T_0=\interior(T)$, and $G_0=\nabla v_H$.
  With this convention, Fubini's theorem and $\abs{G_y(s)}\leq\abs{\nabla v_H(s,y)}$ show for all $d\geq2$ that
  \begin{equation*}
    \begin{aligned}
      \int_T\frac{\abs{\partial_{11}v_H\partial_{22}v_H-(\partial_{12}v_H)^2}}{\bigl(1+\abs{\nabla v_H}\bigr)^3}\d{x}
       & =\int_{P_{12}(T)}\int_{T_y}\frac{\abs{\det\Diff_s G_y(s)}}{\bigl(1+\abs{\nabla v_H(s,y)}\bigr)^3}\d{s}\d{y} \\
       & \leq\int_{P_{12}(T)}\int_{T_y}\frac{\abs{\det\Diff_s G_y(s)}}{\bigl(1+\abs{G_y(s)}\bigr)^3}\d{s}\d{y}.
    \end{aligned}
  \end{equation*}
  For all $y\in P_{12}(T)$, set $U_y\coloneqq\set{s\in T_y\given\det\Diff_s G_y(s)\neq0}$.
  The change-of-variables formula~\cref{eq:changeOfVariables} applied to $U=U_y$, $F=G_y$, $\det\Diff F=\det\Diff_s G_y$, and $\omega(r)=(1+\abs{r})^{-3}$ yields, for all $y\in P_{12}(T)$,
  \begin{equation*}
    \int_{T_y}\frac{\abs{\det\Diff_s G_y(s)}}{\bigl(1+\abs{G_y(s)}\bigr)^3}\d{s}
    =\int_{U_y}\frac{\abs{\det\Diff_s G_y(s)}}{\bigl(1+\abs{G_y(s)}\bigr)^3}\d{s}
    \eqreff{eq:changeOfVariables}{=}
    \int_{\R^{2}}
    \frac{\#\set{s\in U_y\given G_y(s)=r}}
    {(1+\abs{r})^3}\d{r}.
  \end{equation*}
  Fix $y\in P_{12}(T)$, $r\in\R^2$, and suppose that $s\in U_y$ satisfies $G_y(s)=r$.
  Recall that $G_y\colon T_y\to\R^2$ is a polynomial of degree $p-1$.
  Extend $G_y$ to the unique polynomial $\GG_y\colon\C^2\to\C^2$ such that $\GG_y\vert_{T_y}\equiv G_y$.
  Since $s\in U_y\subseteq T_y$, the complex Jacobian satisfies $\Diff_s\GG_y(s)=\Diff_sG_y(s)$ and, hence, $\det\Diff_s\GG_y(s)\neq 0$.
  By the inverse function theorem in $\C^2$, $\GG_y$ is injective near $s$.
  In particular, $s$ is a geometrically isolated solution of $\GG_y(z)=r$.
  Hence,~\cref{lem:bezout} with $m=2$ and $k=p-1$~yields
  \begin{equation*}
    \#\set{s\in U_y\given G_y(s)=r}
    =\#\set{s\in U_y\given \GG_y(s)=r}
    \leq(p-1)^2\quad\text{for all $y\in P_{12}(T)$ and all $r\in\R^2$}.
  \end{equation*}
  The combination of the previous three displayed formulas together with $\abs{P_{12}(T)}\leq\diam(T)^{d-2}$ and $\int_0^{+\infty}s(1+s)^{-3}\d{s}=1/2$ gives
  \begin{equation*}
    \begin{aligned}
      \int_T\frac{\abs{\partial_{11}v_H\partial_{22}v_H-(\partial_{12}v_H)^2}}{\bigl(1+\abs{\nabla v_H}\bigr)^3}\d{x}
      \leq\int_{P_{12}(T)}\int_{\R^2}\frac{(p-1)^2}{(1+\abs{r})^3}\d{r}\d{y}
      \leq\abs{P_{12}(T)}\int_{\R^2}\frac{(p-1)^2}{(1+\abs{r})^3}\d{r} \\
      \leq2\pi(p-1)^2\diam(T)^{d-2}\int_0^{+\infty}\frac{s}{(1+s)^3}\d{s}
      =\pi(p-1)^2\diam(T)^{d-2}.
    \end{aligned}
  \end{equation*}
  The analogous argument with $P_{ij}$ replacing $P_{12}$ proves that
  \begin{equation*}
    \int_T\frac{\abs{\partial_{ii}v_H\partial_{jj}v_H-(\partial_{ij}v_H)^2}}{\bigl(1+\abs{\nabla v_H}\bigr)^3}\d{x}
    \leq\pi(p-1)^2\diam(T)^{d-2}\quad\text{for all $1\leq i<j\leq d$}.
  \end{equation*}
  Moreover, $\abs{\Delta v_H}\leq\sum_{i=1}^d\abs{\partial_{ii}v_H}$ and~\cref{eq:geometric:step2} for $a=3$ yield
  \begin{equation*}
    \int_T\frac{\abs{\Delta v_H}^2}{\bigl(1+\abs{\nabla v_H}\bigr)^3}\d{x}
    \leq\norm{\Delta v_H}_{L^\infty(T)}\sum_{i=1}^d\int_T\frac{\abs{\partial_{ii}v_H}}{\bigl(1+\abs{\nabla v_H}\bigr)^3}\d{x}
    \eqreff*{eq:geometric:step2}{\leq}d(p-1)\diam(T)^{d-1}\norm{\Delta v_H}_{L^\infty(T)}.
  \end{equation*}
  The sum over $1\leq i<j\leq d$ in the identity
  \begin{equation*}
    \abs{\Diff^2v_H}_{\textnormal{F}}^2=(\Delta v_H)^2-2\sum_{1\leq i<j\leq d}(\partial_{ii}v_H\partial_{jj}v_H-(\partial_{ij}v_H)^2)
  \end{equation*}
  contains $d(d-1)/2$ summands.
  The combination of the previous three displayed formulas yields
  \begin{equation*}
    \begin{aligned}
      \int_T\frac{\abs{\Diff^2v_H}_{\textnormal{F}}^2}{\bigl(1+\abs{\nabla v_H}\bigr)^3}\d{x}
       & \leq\int_T\frac{\abs{\Delta v_H}^2}{\bigl(1+\abs{\nabla v_H}\bigr)^3}\d{x}
      +2\sum_{1\leq i<j\leq d}\int_T\frac{\abs{\partial_{ii}v_H\partial_{jj}v_H-(\partial_{ij}v_H)^2}}{\bigl(1+\abs{\nabla v_H}\bigr)^3}\d{x} \\
       & \leq d(p-1)\diam(T)^{d-1}\norm{\Delta v_H}_{L^\infty(T)}
      +\pi d(d-1)(p-1)^2\diam(T)^{d-2}.
    \end{aligned}
  \end{equation*}
  Finally, $\diam(T)\leq\gamma h_T$ and the inverse inequality~\cref{eq:inverseInfinity} conclude the proof of~\cref{eq:geometric2} with constant $\const{C}{Hess,2}\coloneqq \max\set{ d(p-1)\gamma^{d-1}, \pi d(d-1)(p-1)^2\gamma^{d-2} }$.
\end{proof}
\section{Estimator stability for arbitrary polynomial degree}\label{sec:stab}
\subsection{\texorpdfstring
  {Failure of the inverse-type estimate~\cref{eq:falseInverseEstimate}}
  {Failure of the inverse-type estimate}}\label{subsec:inverseFalse}
The following result shows that the inverse-type estimate~\cref{eq:falseInverseEstimate} fails in every Lagrange finite element space $\XX_H^p$ with $p \geq 2$ as soon as $\vec A$ is non-affine, i.e., as soon as the PDE~\cref{eq:PDE} is nonlinear.
Throughout, we employ the notation $\Diff_\xi^2\vec A(\xi)[\chi,\zeta]\coloneqq\Diff_\xi^2\vec A(\xi)[\chi]\zeta\in\R^d$ for all $\xi,\chi,\zeta\in\R^d$.
\begin{proposition}
  \label{prop:falseInverseEstimate}
  Suppose that $\vec A \in [C^2(\R^{d})]^{d}$ satisfies $\Diff_\xi^2 \vec A(\xi_0) \neq 0$ for some $\xi_0 \in \R^d$, i.e., $\vec A$ is non-affine.
  Let $\TT_H\in\T$ and $T\in\TT_H$.
  Suppose that every vertex of $T$ lies in $\Omega$.
  Then, there exist sequences $(v_{H,n})_{n\in\N}$ and $(w_{H,n})_{n\in\N}$
  in $\XX_H^2$ such that
  \begin{equation*}
    h_T\norm{\div(\vec{A}(\nabla v_{H,n})-\vec{A}(\nabla w_{H,n}))}_{L^2(T)}\:\xrightarrow{n\to+\infty}\:+\infty
    \quad\text{and}\quad
    \norm{\nabla(v_{H,n}-w_{H,n})}_{L^2(\Omega)}\:\xrightarrow{n\to+\infty}\:0.
  \end{equation*}
  In particular, the estimate~\cref{eq:falseInverseEstimate} fails for every polynomial degree $p\geq 2$ in~\cref{eq:femspace}.
\end{proposition}
\begin{proof}
  The proof is split into five steps.
  The idea is to construct sequences $v_{H,n},w_{H,n}$ in $\XX_H^2$ such that $\norm{\nabla(v_{H,n}-w_{H,n})}_{L^2(\Omega)}=\OO(n^{-1})$ and $\Diff^2v_{H,n}\vert_T=\Diff^2w_{H,n}\vert_T$ but $\norm{\Diff^2v_{H,n}}_{L^\infty(T)}=\norm{\Diff^2w_{H,n}}_{L^\infty(T)}=n^4$ and then to exploit the nonlinearity of $\vec{A}$.

  \emph{Step 1.}
  We argue by contradiction to show that there exist $\xi, \chi, \zeta\in\R^d$ such that $\chi\cdot\Diff_\xi^2\vec A(\xi)[\chi,\zeta]\neq0$.
  To this end, suppose that $\chi\cdot\Diff_\xi^2\vec A(\xi)[\chi,\zeta]=0$ for all $\xi, \chi, \zeta\in\R^d$.
  Then,
  \begin{equation*}
    0=(\chi+\zeta)\cdot\Diff_\xi^2\vec A(\xi)[\chi+\zeta,\zeta]
    =\chi\cdot\Diff_\xi^2\vec A(\xi)[\zeta,\zeta]+\zeta\cdot\Diff_\xi^2\vec A(\xi)[\chi,\zeta]
    \quad\text{for all $\xi, \chi, \zeta\in\R^d$}.
  \end{equation*}
  Together with the symmetry of $\Diff_\xi^2\vec A(\xi)$, this gives $\chi\cdot\Diff_\xi^2\vec A(\xi)[\zeta,\zeta]=-\zeta\cdot\Diff_\xi^2\vec A(\xi)[\chi, \zeta]=-\zeta\cdot\Diff_\xi^2\vec A(\xi)[\zeta,\chi]=0$.
  Since $\chi$ is arbitrary, it follows that $\Diff_\xi^2\vec A(\xi)[\zeta,\zeta]=0$ for all $\xi,\zeta\in\R^d$.
  A polarization identity for the symmetric bilinear map $\Diff_\xi^2\vec A(\xi)$ therefore gives
  \begin{equation*}
    2\Diff_\xi^2\vec A(\xi)[\chi,\zeta]
    =
    \Diff_\xi^2\vec A(\xi)[\chi+\zeta,\chi+\zeta]
    -\Diff_\xi^2\vec A(\xi)[\chi,\chi]
    -\Diff_\xi^2\vec A(\xi)[\zeta,\zeta]
    =0
    \quad\text{for all $\xi, \chi, \zeta\in\R^d$}.
  \end{equation*}
  Hence, $\Diff_\xi^2\vec A(\xi)=0$ for all $\xi\in\R^d$, which contradicts the assumption that $\vec A$ is non-affine.

  \emph{Step 2.}
  By Step~1, we may choose $\xi_0, \chi_0, \zeta_0\in\R^d$ with $\abs{\chi_0}=\abs{\zeta_0}=1$ such that $\chi_0\cdot\Diff_\xi^2\vec A(\xi_0)[\chi_0,\zeta_0]>0$.
  Fix $x_0\in\interior(T)$.
  By the continuity of $\Diff_\xi^2\vec A$, there exists $\delta>0$ such that
  \begin{equation}\label{eq:deltaDef}
    B_\delta(x_0)\subset\interior(T) \quad\text{ and }\quad \chi_0\cdot\Diff_\xi^2\vec A(\xi)[\chi_0,\zeta_0]\geq\delta \quad\text{for all $\xi\in B_{2\delta}(\xi_0)$,
    }
  \end{equation}
  where $B_r(x)$ denotes the open Euclidean ball of radius $r$ centered at $x$.
  Since all vertices of $T$ lie in $\Omega$, there exists $\vec\varphi_H\in[\XX_H^1]^d$ such that $\vec\varphi_H(x)=x-x_0$ for all $x\in T$.
  For $n\in\N$, define
  \begin{equation*}
    w_{H,n}\coloneqq\xi_0\cdot\vec\varphi_H
    +\tfrac12 n^4(\chi_0\cdot\vec\varphi_H)^2\in\XX_H^2
    \quad\text{ and }\quad
    v_{H,n}\coloneqq w_{H,n}+n^{-1}\zeta_0\cdot\vec\varphi_H\in\XX_H^2.
  \end{equation*}
  Hence, $\norm{\nabla(v_{H,n}-w_{H,n})}_{L^2(\Omega)} =n^{-1}\norm{\nabla(\zeta_0\cdot\vec\varphi_H)}_{L^2(\Omega)}\to0$ as $n\to+\infty$.

  \emph{Step 3.}
  Define $S_n\coloneqq\set{x\in B_\delta(x_0)\given \abs{\chi_0\cdot(x-x_0)}<\delta n^{-4}}\subseteq B_\delta(x_0)\subset\interior(T)$ for all $n\in\N$.
  To obtain a lower bound for $\abs{S_n}$, consider an orthogonal matrix $\vec Q\in\R^{d\times d}$ with first column $\chi_0$.
  The affine diffeomorphism $y\mapsto x_0+\vec Qy$ preserves volume and maps $\widetilde{S}_n\coloneqq\set{y\in B_\delta(0)\given \abs{y_1}<\delta n^{-4}}$ onto $S_n$, i.e., $\abs{S_n}=\abs{\widetilde{S}_n}$.
  Moreover, the affine diffeomorphism $\Phi_n(y)\coloneqq(n^{-4}y_1,y_2,\dots,y_d)$ maps $B_\delta(0)$ into $\widetilde S_n$ and satisfies $\det\Diff\Phi_n=n^{-4}$.
  Hence, the change-of-variables formula gives
  \begin{equation}\label{eq:measureSn}
    \abs{S_n}
    =\abs{\widetilde S_n}
    \geq\abs{\Phi_n(B_\delta(0))}
    =\int_{B_\delta(0)}\abs{\det\Diff\Phi_n}\d{y}
    =n^{-4}\abs{B_\delta(0)}
    \quad\text{for all $n\in\N$}.
  \end{equation}

  \emph{Step 4.}
  The definitions of $\vec{\varphi}_H$, $v_{H,n}$, and $w_{H,n}$ imply that $\Diff^2 v_{H,n}\vert_T=\Diff^2 w_{H,n}\vert_T=n^4\chi_0\chi_0^\top$.
  The chain rule and the identity $M:(\chi_0\chi_0^\top)=\chi_0\cdot M\chi_0$ for all $M\in\R^{d\times d}$ therefore yield,
  for all $n\in\N$ and all $x\in\interior(T)$,
  \begin{equation*}
    \begin{aligned}
      \div\bigl(\vec A(\nabla v_{H,n})-\vec A(\nabla w_{H,n})\bigr)(x)
       & =
      \Bigl[\Diff_\xi\vec A\bigl(\nabla v_{H,n}(x)\bigr)
        -\Diff_\xi\vec A\bigl(\nabla w_{H,n}(x)\bigr)\Bigr]
      :(n^4\chi_0\chi_0^\top)                                              \\
       & =n^4\chi_0\cdot\Bigl[\Diff_\xi\vec A\bigl(\nabla v_{H,n}(x)\bigr)
        -\Diff_\xi\vec A\bigl(\nabla w_{H,n}(x)\bigr)\Bigr]\chi_0.
    \end{aligned}
  \end{equation*}
  For all $n\in\N$ and $x\in \interior(T)$, define $g_{n,x}\colon[0,n^{-1}]\to\R$ by $g_{n,x}(t)\coloneqq\chi_0\cdot \Diff_\xi\vec A(\nabla w_{H,n}(x)+t\zeta_0)\chi_0$.
  Since $\nabla v_{H,n}\vert_T=\nabla w_{H,n}\vert_T+n^{-1}\zeta_0$ by definition,
  the previous displayed formula shows that
  \begin{equation}\label{eq:gDef}
    \div\bigl(\vec A(\nabla v_{H,n})-\vec A(\nabla w_{H,n})\bigr)(x)
    =n^4\bigl(g_{n,x}(n^{-1})-g_{n,x}(0)\bigr)
    \;\text{for all $n\in\N$ and all $x\in \interior(T)$.}
  \end{equation}
  Moreover, the chain rule and the symmetry of $\Diff_\xi^2\vec A$ imply that, for all $n\in\N$ and all $x\in\interior(T)$,
  \begin{equation}\label{eq:gDeriv}
    g_{n,x}'(t)= \chi_0\cdot \Diff_\xi^2\vec A\bigl(\nabla w_{H,n}(x)+t\zeta_0\bigr) [\chi_0,\zeta_0]
    \quad\text{for all $0\leq t\leq n^{-1}$}.
  \end{equation}

  \emph{Step 5.}
  Recall $S_n\subset\interior(T)$ and $g_{n,x}$ from Steps~3 and~4, respectively.
  Fix $n\in\N$ with $n^{-1}\leq\delta$ and $x\in S_n$.
  The definitions of $\vec{\varphi}_H$ and $w_{H,n}$ imply that $\nabla w_{H,n}(x)=\xi_0+n^4(\chi_0\cdot(x-x_0))\chi_0$.
  Hence, $\abs{\nabla w_{H,n}(x)-\xi_0} =n^4\abs{\chi_0\cdot(x-x_0)}<\delta$.
  For $t\in[0,n^{-1}]$, the triangle inequality and $\abs{\zeta_0}=1$ imply $\abs{\nabla w_{H,n}(x)+t\zeta_0-\xi_0} \leq\abs{\nabla w_{H,n}(x)-\xi_0}+t<2\delta$.
  Hence, \cref{eq:gDeriv,eq:deltaDef} give
  \begin{equation}\label{eq:boundgDeriv}
    g_{n,x}'(t)\eqreff{eq:gDeriv}{=} \chi_0\cdot \Diff_\xi^2\vec A\bigl(\nabla w_{H,n}(x)+t\zeta_0\bigr) [\chi_0,\zeta_0]
    \eqreff{eq:deltaDef}\geq\delta
    \quad\text{for all $0\leq t\leq n^{-1}$.}
  \end{equation}
  The identity~\cref{eq:gDef}, the fundamental theorem of calculus, and~\cref{eq:boundgDeriv} give, for all $n\in\N$ with $n^{-1}\leq\delta$ and all $x\in S_n$,
  \begin{equation*}
    \div\bigl(\vec A(\nabla v_{H,n})-\vec A(\nabla w_{H,n})\bigr)(x)
    \eqreff{eq:gDef}{=}n^4\bigl(g_{n,x}(n^{-1})-g_{n,x}(0)\bigr)
    =n^4\int_0^{n^{-1}}g_{n,x}'(t)\d{t}
    \eqreff{eq:boundgDeriv}{\geq}\delta n^3.
  \end{equation*}
  Together with~\cref{eq:measureSn}, this implies that, for all $n\in\N$ with $n^{-1}\leq\delta$,
  \begin{equation*}
    \begin{aligned}
      h_T\norm{\div\bigl(\vec A(\nabla v_{H,n})
        -\vec A(\nabla w_{H,n})\bigr)}_{L^2(T)}
       & \geq h_T\norm{\div\bigl(\vec A(\nabla v_{H,n})
      -\vec A(\nabla w_{H,n})\bigr)}_{L^2(S_n)}         \\
       & \geq h_T\delta n^3\abs{S_n}^{1/2}
      \eqreff{eq:measureSn}{\geq}
      h_T\delta\abs{B_\delta(0)}^{1/2}n\:\xrightarrow{n\to+\infty}\:+\infty.
    \end{aligned}
  \end{equation*}
  This concludes the proof.
\end{proof}
\subsection{Local stability of the volume residual}\label{subsec:localVol}
This subsection is devoted to the central estimate~\cref{eq:keyEstimate} for the stability of the volume estimator term.
To simplify the notation, we abbreviate the volume residual $R_T\colon\PP^p(T)\to L^2(T)$ on a single simplex $T\in\TT_H$ by
\begin{equation}\label{eq:defLocalElementRes}
  R_T(v_H)\coloneqq (f-\div_{\TT_0}\vec f)\vert_T +\div\bigl(\vec A(\nabla v_H)\bigr) \quad\text{for all $v_H\in\PP^p(T)$},
\end{equation}
where $\div_{\TT_0}$ denotes the $\TT_0$-piecewise divergence.
Thus, $R_H(v_H)\vert_T=R_T(v_H\vert_T)$ for the volume residual $R_H$ from~\cref{eq:defElementRes} and all $v_H\in\XX_H^p$.
The following proposition gives the precise statement.
\begin{proposition}[local stability of the volume residual]\label{prop:localStab}
  Let $p\in\N$ be an arbitrary polynomial degree.
  Suppose that the flux function $\vec{A}$ in~\cref{eq:PDE} satisfies~\crefrange{D1}{D3}.
  Suppose that $f\in L^2(\Omega)$ and $\vec f\in[L^2(\Omega)]^d$ satisfy $f\vert_T-\div(\vec f\vert_T)\in L^{\max\{2,d\}}(T)$ for all $T\in\TT_0$.
  Let $\TT_H\in\T$ and $T\in\TT_H$ be arbitrary.
  Then, there exists a constant $\const{C}{vol}>0$ such that
  \begin{equation}\label{eq:localVolStability}
    \begin{aligned}
       & h_T\abs[\big]{\norm{R_T(v_H)}_{L^2(T)}-  \norm{R_T(w_H)}_{L^2(T)}}                                                              \\
       & \quad\leq\const{C}{vol}\,\bigl(1+\norm{f-\div_{\TT_0}\vec{f}}_{L^{\max\{2,d\}}(T)}\bigr)^{1/2}\,\norm{\nabla(v_H-w_H)}_{L^2(T)}
      \;\text{ for all $v_H, w_H\in\PP^p(T)$}.
    \end{aligned}
  \end{equation}
  The constant $\const{C}{vol}$ depends only on the uniform shape regularity constant~$\gamma$ from~\cref{eq:shapeRegular}, the dimension~$d$, the polynomial degree~$p$, the matrix $\vec{B}$ from~\cref{D2}, and the constants $\const{C}{pert}$ and $\const{C}{dec}$ from~\crefrange{D2}{D3}.
  For $d=1$, it additionally depends on the length $\abs{\Omega}$.
\end{proposition}
The proof of~\cref{prop:localStab} requires three auxiliary lemmas.
Throughout the remainder of this subsection, let $p\in\N$, $\TT_H\in\T$, and $T\in\TT_H$ be arbitrary but fixed.
For any measurable $\omega\subseteq\R^d$, we use the notation $\scalarproduct{\cdot}{\cdot}_{L^2(\omega)}$ for the usual $L^2$-scalar product on $L^2(\omega)$, $[L^2(\omega)]^d$, and $[L^2(\omega)]^{d\times d}$.
The first lemma expresses the left-hand side of~\cref{eq:localVolStability} as an integral and identifies the two terms to be estimated subsequently.
\begin{lemma}\label{lem:FTC}
  Suppose that the flux function $\vec{A}$ in~\cref{eq:PDE} satisfies~\cref{D1}.
  Let $v_H, w_H\in\PP^p(T)$ be arbitrary.
  Define $\sigma_H\colon[0,1]\to\PP^p(T)$ by $\sigma_H(t)\coloneqq w_H+t (v_H-w_H)$.
  Then, the map $t\mapsto\norm{R_T(\sigma_H(t))}_{L^2(T)}$ is Lipschitz continuous on $[0,1]$.
  In particular, it is differentiable almost everywhere on $(0,1)$ and there holds
  \begin{equation}\label{eq:FTC}
    \norm{R_T(v_H)}_{L^2(T)}-\norm{R_T(w_H)}_{L^2(T)}
    =\int_0^1\frac{\d}{\d t}\norm{R_T(\sigma_H(t))}_{L^2(T)}\d{t}.
  \end{equation}
  Moreover, for almost every $t\in(0,1)$, the derivative reads:
  If $\norm{R_T(\sigma_H(t))}_{L^2(T)}>0$, then
  \begin{equation}\label{eq:explicitDerivative}
    \begin{aligned}
      \frac{\d}{\d t}\norm{R_T(\sigma_H(t))}_{L^2(T)}
       & =
      \frac{
      \scalarproduct{R_T(\sigma_H(t))}
      {\Diff_\xi\vec{A}(\nabla\sigma_H(t)):\Diff^2(v_H-w_H)}_{L^2(T)}
      }{
        \norm{R_T(\sigma_H(t))}_{L^2(T)}
      }          \\
       & \qquad+
      \frac{
        \scalarproduct{R_T(\sigma_H(t))}
        {\Diff_\xi^2\vec{A}(\nabla\sigma_H(t))
          [\nabla(v_H-w_H)]:\Diff^2\sigma_H(t)}_{L^2(T)}
      }{
        \norm{R_T(\sigma_H(t))}_{L^2(T)}
      }.
    \end{aligned}
  \end{equation}
  If $\norm{R_T(\sigma_H(t))}_{L^2(T)}=0$, then $\frac{\d}{\d t}\norm{R_T(\sigma_H(t))}_{L^2(T)}=0$.
\end{lemma}
\begin{proof}
  Define $\Phi\colon[0,1]\times T\to\R$ by $\Phi(t,x)\coloneqq[\div(\vec{A}(\nabla\sigma_H(t)))](x)$.
  Since $(t,x)\mapsto[\sigma_H(t)](x)\in C^\infty([0,1]\times T)$ and $\vec{A}\in[C^{2}(\R^{d})]^{d}$ by~\cref{D1}, the chain rule shows that $\Phi\in C^1([0,1]\times T)$.
  As $R_T(\sigma_H(t))=(f-\div_{\TT_0}\vec f)\vert_T+\Phi(t,\cdot)$, the reverse triangle inequality and the fundamental theorem of calculus give, for all $0\leq s\leq t\leq1$,
  \begin{equation*}
    \begin{aligned}
       & \abs[\big]{\norm{R_T(\sigma_H(t))}_{L^2(T)}-\norm{R_T(\sigma_H(s))}_{L^2(T)}}
      \leq\norm{\Phi(t, \cdot)-\Phi(s,\cdot)}_{L^2(T)}                                                                   \\
       & \qquad\qquad=\biggl(\int_T\Bigl\lvert\int_s^t{\partial_\tau}\Phi(\tau,x)\d{\tau}\Bigr\rvert^2\d{x}\biggr)^{1/2}
      \leq\abs{T}^{1/2}\,\abs{t-s}\,\max_{(\tau,x)\in[0,1]\times T}\abs[\big]{{\partial_\tau}\Phi(\tau,x)}.
    \end{aligned}
  \end{equation*}
  Hence, the map $t\mapsto\norm{R_T(\sigma_H(t))}_{L^2(T)}$ is Lipschitz continuous and, by Rademacher's theorem, differentiable almost everywhere on $(0,1)$.
  The fundamental theorem of calculus for Lipschitz continuous functions therefore establishes~\cref{eq:FTC}.

  To prove~\cref{eq:explicitDerivative}, fix $t_0\in(0,1)$ at which $t\mapsto\norm{R_T(\sigma_H(t))}_{L^2(T)}$ is differentiable.
  Lebesgue's dominated convergence theorem allows differentiation under the integral sign to verify
  \begin{equation*}
    \frac{\d}{\d t}\norm{R_T(\sigma_H(t))}_{L^2(T)}^2
    \big\vert_{t=t_0}=2\,\scalarproduct{R_T(\sigma_H(t_0))}{{\partial_t}\Phi(t_0,\cdot)}_{L^2(T)}.
  \end{equation*}
  If $\norm{R_T(\sigma_H(t_0))}_{L^2(T)}>0$, the scalar chain rule implies
  \begin{equation*}
    \frac{\d}{\d t}\norm{R_T(\sigma_H(t))}_{L^2(T)}\vert_{t=t_0}
    =\frac{
      \scalarproduct{R_T(\sigma_H(t_0))}
      {{\partial_t}\Phi(t_0,\cdot)}_{L^2(T)}
    }{
      \norm{R_T(\sigma_H(t_0))}_{L^2(T)}
    }.
  \end{equation*}
  Since ${\partial_t}\Phi(t_0,\cdot)=\frac{\d}{\d t}[\Diff_\xi\vec{A}(\nabla\sigma_H(t)):\Diff^2\sigma_H(t)]\vert_{t=t_0}$, the product and chain rules give
  \begin{equation*}
    {\partial_t}\Phi(t_0,\cdot)
    =\Diff_\xi\vec{A}(\nabla\sigma_H(t_0)):\Diff^2(v_H-w_H)
    +\Diff_\xi^2\vec{A}(\nabla\sigma_H(t_0))[\nabla(v_H-w_H)]:\Diff^2\sigma_H(t_0).
  \end{equation*}
  The combination of the previous two displayed formulas proves~\cref{eq:explicitDerivative}.
  If $\norm{R_T(\sigma_H(t_0))}_{L^2(T)}=0$, then the map $t\mapsto\norm{R_T(\sigma_H(t))}_{L^2(T)}$ has a minimum at $t_0$ and hence its derivative at $t_0$ vanishes.
  This concludes the proof.
\end{proof}
The second lemma in this subsection shows that the assumptions~\crefrange{D1}{D3} imply a decay of $\Diff_\xi\vec{A}(\xi)-\vec{B}$ and, consequently, also the global Lipschitz continuity of $\vec{A}$.
\begin{lemma}\label{lem:LipA}
  Suppose that the flux function $\vec{A}$ in~\cref{eq:PDE} satisfies~\crefrange{D1}{D3}.
  Then,
  \begin{equation}\label{eq:decayDA}
    \abs{\Diff_\xi\vec{A}(\xi)-\vec{B}}_{\textnormal{F}}
    \leq\frac{\const{C}{dec}}{1+\abs{\xi}}
    \leq\const{C}{dec}
    \quad\text{for all $\xi\in\R^{d}$}.
  \end{equation}
  In particular, $\vec{A}$ is Lipschitz continuous with constant $\const{C}{Lip}\coloneqq\abs{\vec{B}}_{\textnormal{F}}+\const{C}{dec}$, i.e.,
  \begin{equation}\label{eq:Lip}
    \abs{\vec{A}(\xi)-\vec{A}(\chi)}
    \leq
    \const{C}{Lip}\,\abs{\xi-\chi}
    \quad\text{for all $\xi,\chi\in\R^{d}$}.
  \end{equation}
\end{lemma}
\begin{proof}
  The proof is split into two steps.

  \emph{Step 1.}
  Let $j\in\{1,\dots,d\}$, $t>0$, and $\xi\in\R^d$ with $\abs{\xi}>t$.
  Denote by $e_j\in\R^d$ the $j$-th coordinate vector, i.e., $(e_j)_k=\delta_{jk}$ with Kronecker's delta.
  Taylor's formula applied to $s\mapsto\vec{A}(\xi+se_j)-\vec{B}(\xi+se_j)$ reads
  \begin{equation*}
    \vec{A}(\xi+te_j)-\vec{B}(\xi+te_j)
    -\vec{A}(\xi)+\vec{B}\xi
    =t\bigl(\Diff_\xi\vec{A}(\xi)-\vec{B}\bigr)e_j
    +\int_0^t(t-s)\Diff_\xi^2\vec{A}(\xi+se_j)[e_j,e_j]\d{s}.
  \end{equation*}
  For $0\leq s\leq t$, the reverse triangle inequality gives $\abs{\xi+se_j}\geq\abs{\xi}-s\geq\abs{\xi}-t$.
  Together with the assumption~\cref{D3}, this implies
  \begin{equation*}
    \abs{\Diff_\xi^2\vec{A}(\xi+se_j)[e_j,e_j]}
    \leq \abs{\Diff_\xi^2\vec{A}(\xi+se_j)[e_j]}_{\textnormal{F}}
    \eqreff{D3}{\leq}\frac{\const{C}{dec}}{(1+\abs{\xi+se_j})^2}
    \leq\frac{\const{C}{dec}}{(1+\abs{\xi}-t)^2}.
  \end{equation*}
  The combination of the previous two displayed formulas and the assumption~\cref{D2} shows that
  \begin{equation*}
    \begin{aligned}
      t\abs{\bigl(\Diff_\xi\vec{A}(\xi)-\vec{B}\bigr)e_j}
       & \eqreff*{D2}{\leqpad}2\const{C}{pert}+\int_0^t(t-s)\abs{\Diff_\xi^2\vec{A}(\xi+se_j)[e_j,e_j]}\d{s} \\
       & \leqpad2\const{C}{pert}+\frac{\const{C}{dec}}{(1+\abs{\xi}-t)^2}\int_0^t(t-s)\d{s}
      =2\const{C}{pert}+\frac{\const{C}{dec}t^2}{2(1+\abs{\xi}-t)^2}.
    \end{aligned}
  \end{equation*}
  Hence, $\limsup_{\abs{\xi}\to+\infty}\abs{(\Diff_\xi\vec{A}(\xi)-\vec{B})e_j}\leq2\const{C}{pert}/t$.
  Since $t>0$ is arbitrary, it follows that $\lim_{\abs{\xi}\to+\infty}\abs{(\Diff_\xi\vec{A}(\xi)-\vec{B})e_j}=0$ for all $j=1,\dots,d$.
  Consequently, $\lim_{\abs{\xi}\to+\infty}\abs{\Diff_\xi\vec{A}(\xi)-\vec{B}}_{\textnormal{F}}=0$.

  \emph{Step 2.}
  Let $\xi\in\R^d\setminus\{0\}$.
  Step~1 and the fundamental theorem of calculus imply
  \begin{equation*}
    \vec{B}-\Diff_\xi\vec{A}(\xi)
    =\lim_{R\to+\infty}\bigl(\Diff_\xi\vec{A}(R\xi)-\Diff_\xi\vec{A}(\xi)\bigr)
    =\lim_{R\to+\infty}\int_1^R\Diff_\xi^2\vec{A}(r\xi)[\xi]\d{r}
    =\int_1^{+\infty}\Diff_\xi^2\vec{A}(r\xi)[\xi]\d{r}.
  \end{equation*}
  The assumption~\cref{D3} therefore yields
  \begin{equation*}
    \abs{\vec{B}-\Diff_\xi\vec{A}(\xi)}_{\textnormal{F}}
    \leq\int_1^{+\infty}\abs{\Diff_\xi^2\vec{A}(r\xi)[\xi]}_{\textnormal{F}}\d{r}
    \eqreff{D3}{\leq}\const{C}{dec}\int_1^{+\infty}\frac{\abs{\xi}}{(1+\abs{r\xi})^2}\d{r}
    =\frac{\const{C}{dec}}{1+\abs{\xi}}.
  \end{equation*}
  The continuity of both sides extends this estimate to $\xi=0$ and establishes~\cref{eq:decayDA}.
  Finally, it follows from~\cref{eq:decayDA} and the triangle inequality that $\sup_{\xi\in\R^{d}}\abs{\Diff_\xi\vec{A}(\xi)}_{\textnormal{F}}\leq\abs{\vec{B}}_{\textnormal{F}}+\const{C}{dec}=\const{C}{Lip}$.
  The fundamental theorem of calculus thus proves that, for all $\xi,\chi\in\R^d$,
  \begin{equation*}
    \abs{\vec{A}(\xi)-\vec{A}(\chi)}
    =\abs[\big]{\int_0^1\Diff_\xi \vec{A}(\xi+t(\chi-\xi))[\chi-\xi]\d{t}}
    \leq\int_0^1\abs{\Diff_\xi \vec{A}(\xi+t(\chi-\xi))}_{\textnormal{F}}\abs{\chi-\xi}\d{t}
    \leq\const{C}{Lip}\abs{\xi-\chi}.
  \end{equation*}
  This concludes the proof of~\cref{eq:Lip}.
\end{proof}
The third lemma in this subsection exploits the assumption~\cref{D2} to bound $\div(\vec B\nabla v_H)$ by the local volume residual, up to a data term and a term of order $h_T^{d/2-1}$.
\begin{lemma}\label{lem:laplacianEstimate}
  Suppose that the flux function $\vec A$ in~\cref{eq:PDE} satisfies~\cref{D1,D2}.
  Let $\vec B$ be the matrix from~\cref{D2}.
  Then, there exists a constant $\const{C}{res}>0$ such that
  \begin{equation}\label{eq:laplacianEstimate}
    \norm{\div(\vec B\nabla v_H)}_{L^2(T)}
    \leq
    \norm{R_T(v_H)}_{L^2(T)}
    +\norm{f-\div_{\TT_0}\vec{f}}_{L^2(T)}
    +\const{C}{res}\,h_T^{d/2-1}
    \;\text{for all $v_H\in\PP^p(T)$}.
  \end{equation}
  The constant $\const{C}{res}$ depends only on the uniform shape regularity constant~$\gamma$ from~\cref{eq:shapeRegular}, the dimension~$d$, the polynomial degree~$p$, and the constant $\const{C}{pert}$ from~\cref{D2}.
\end{lemma}
\begin{proof}
  The idea of the proof is to write the volume residual as a perturbed linear residual and then to exploit~\cref{D2}.
  If $v_H\in\PP^1(T)$, then $\div(\vec B\nabla v_H)=0$ and the estimate~\cref{eq:laplacianEstimate} follows immediately.
  Without loss of generality, we thus suppose that $p\geq2$.
  Integration by parts justified by~\cref{D1}, the assumption~\cref{D2}, and Hölder's inequality give
  \begin{equation*}
    \begin{aligned}
       & \abs{\scalarproduct{
          \div(
          \vec A(\nabla v_H)-\vec B\nabla v_H
          )
        }{
          \div(\vec B\nabla v_H)
      }_{L^2(T)}}              \\
       & \eqpad
      \abs{\scalarproduct{
          \bigl(
          \vec A(\nabla v_H)-\vec B\nabla v_H
          \bigr)\cdot\vec n
        }{
          \div(\vec B\nabla v_H)
        }_{L^2(\partial T)}
        -
        \scalarproduct{
          \vec A(\nabla v_H)-\vec B\nabla v_H
        }{
          \nabla\div(\vec B\nabla v_H)
      }_{L^2(T)}}              \\
       & \eqreff*{D2}{\leqpad}
      \const{C}{pert}
      \Bigl(
      \norm{\div(\vec B\nabla v_H)}_{L^1(\partial T)}
      +
      \norm{\nabla\div(\vec B\nabla v_H)}_{L^1(T)}
      \Bigr)                   \\
       & \leqpad
      \const{C}{pert}
      \Bigl(
      \abs{\partial T}^{1/2}
      \norm{\div(\vec B\nabla v_H)}_{L^2(\partial T)}
      +
      \abs{T}^{1/2}\norm{\nabla\div(\vec B\nabla v_H)}_{L^2(T)}
      \Bigr).
    \end{aligned}
  \end{equation*}
  The sum of the squared inverse trace inequality~\cref{eq:inverseTrace} for polynomial degree $p-2$ over all $(d-1)$-dimensional faces of $T$ and $\abs{\partial T}\leq (d+1)\diam(T)^{d-1}\leq(d+1)\gamma^{d-1}h_T^{d-1}$ show that
  \begin{equation*}
    \begin{aligned}
      \abs{\partial T}
      \norm{\div(\vec B\nabla v_H)}_{L^2(\partial T)}^2
       & \eqreff*{eq:inverseTrace}{\leqpad}
      \bigl((p-1)(p-2+d)d^{-1}\bigr)\,\frac{\abs{\partial T}^{2}}{\abs{T}}\,
      \norm{\div(\vec B\nabla v_H)}_{L^2(T)}^2 \\
       & \leqpad
      \bigl((p-1)(p-2+d)d^{-1}\bigr)
      (d+1)^2\gamma^{2(d-1)}h_T^{d-2}
      \norm{\div(\vec B\nabla v_H)}_{L^2(T)}^2.
    \end{aligned}
  \end{equation*}
  Moreover, the inverse inequality~\cref{eq:inverseGradient} and $\abs{T}^{1/2}=h_T^{d/2}$ yield
  \begin{equation*}
    \abs{T}^{1/2}\norm{\nabla\div(\vec B\nabla v_H)}_{L^2(T)}
    = h_T^{d/2}\norm{\nabla\div(\vec B\nabla v_H)}_{L^2(T)}
    \eqreff{eq:inverseGradient}{\leq}
    \const{C}{inv,2}h_T^{d/2-1}
    \norm{\div(\vec B\nabla v_H)}_{L^2(T)}.
  \end{equation*}
  Set $\const{C}{res}\coloneqq\const{C}{pert}\bigl[(d+1)\bigl((p-1)(p-2+d)d^{-1}\bigr)^{1/2}\gamma^{d-1}+\const{C}{inv,2}\bigr]$.
  The combination of the previous three displayed formulas proves that
  \begin{equation*}
    \abs{\scalarproduct{
        \div(
        \vec A(\nabla v_H)-\vec B\nabla v_H
        )
      }{
        \div(\vec B\nabla v_H)
      }_{L^2(T)}}
    \leq
    \const{C}{res}\,h_T^{d/2-1}\norm{\div(\vec B\nabla v_H)}_{L^2(T)}.
  \end{equation*}
  Together with
  $R_T(v_H)
    =(f-\div_{\TT_0}\vec f)\vert_T+\div(\vec B\nabla v_H)
    +\div(\vec A(\nabla v_H)-\vec B\nabla v_H)$,
  this shows~that
  \begin{equation*}
    \begin{aligned}
       & \norm{\div(\vec B\nabla v_H)}_{L^2(T)}^2 \\
       & \;=
      \scalarproduct{
        R_T(v_H)-f+\div_{\TT_0}\vec{f}
      }{
        \div(\vec B\nabla v_H)
      }_{L^2(T)}
      -
      \scalarproduct{
        \div\bigl(\vec A(\nabla v_H)-\vec B\nabla v_H\bigr)
      }{
        \div(\vec B\nabla v_H)
      }_{L^2(T)}                                  \\
       & \;\leq
      \bigl(
      \norm{R_T(v_H)}_{L^2(T)}
      +\norm{f-\div_{\TT_0}\vec{f}}_{L^2(T)}
      +\const{C}{res}\,h_T^{d/2-1}
      \bigr)
      \norm{\div(\vec B\nabla v_H)}_{L^2(T)}.
    \end{aligned}
  \end{equation*}
  Division by $\norm{\div(\vec B\nabla v_H)}_{L^2(T)}$ if this norm is positive concludes the proof of~\cref{eq:laplacianEstimate}.
\end{proof}
\begin{remark}
  The proof of~\cref{lem:laplacianEstimate} is the only place in the argument where the full strength of the assumption~\cref{D2} is needed.
\end{remark}
\begin{proof}[Proof of \cref{prop:localStab}]
  The proof is split into six steps.
  Step~1 reduces the proof to the case $\vec B=\vec I$ in~\cref{D2}.
  Steps~2--6 prove~\cref{eq:localVolStability} in this case.

  \emph{Step~1 (reduction to~\cref{D2} with $\vec B=\vec I$).}
  Let $\vec{B}^{1/2}$ denote the symmetric positive definite square root of $\vec{B}$ defined by its eigenvalue decomposition and set $\vec{B}^{-1/2}\coloneqq(\vec{B}^{1/2})^{-1}$.
  Define $\widehat{\vec{A}}\colon\R^d\to\R^d$ via $\widehat{\vec{A}}(\widehat{\xi})\coloneqq\vec{B}^{-1/2}\vec{A}(\vec{B}^{-1/2}\widehat{\xi})$ for all $\widehat{\xi}\in\R^{d}$.
  Since $\vec{B}^{-1/2}$ is linear, the assumption~\cref{D1} implies that $\widehat{\vec{A}}\in[C^2(\R^{d})]^{d}$.
  Moreover, $\vec{B}^{-1/2}\vec{B}\vec{B}^{-1/2}=\vec{I}$, and the assumption~\cref{D2} gives
  \begin{equation*}
    \abs{\widehat{\vec{A}}(\widehat{\xi})-\widehat{\xi}}
    =
    \abs{
      \vec{B}^{-1/2}
      \bigl(
      \vec{A}(\vec{B}^{-1/2}\widehat{\xi})
      -
      \vec{B}\vec{B}^{-1/2}\widehat{\xi}
      \bigr)
    }
    \leq
    \abs{\vec{B}^{-1/2}}_{\textnormal{F}}\,\const{C}{pert}.
  \end{equation*}
  Thus, $\widehat{\vec{A}}$ satisfies~\cref{D2} with $\vec{B}=\vec{I}$ and $\const{\widehat C}{pert}\coloneqq\abs{\vec{B}^{-1/2}}_{\textnormal{F}}\,\const{C}{pert}$.
  Moreover, the chain rule yields
  \begin{equation*}
    \Diff_{\widehat\xi}^2\widehat{\vec A}(\widehat\xi)[\chi]
    =
    \Diff_{\widehat\xi}^2\bigl(\vec{B}^{-1/2}\vec{A}(\vec{B}^{-1/2}\widehat{\xi})\bigr)[\chi]
    =\vec B^{-1/2}
    \Diff_\xi^2\vec A(\vec B^{-1/2}\widehat\xi)
    [\vec B^{-1/2}\chi]
    \vec B^{-1/2}.
  \end{equation*}
  Since
  $1+\abs{\widehat\xi}
    \leq 1+\abs{\vec B^{1/2}}_{\textnormal{F}}\abs{\vec B^{-1/2}\widehat\xi}
    \leq\max\set{1,\abs{\vec B^{1/2}}_{\textnormal{F}}}
    (1+\abs{\vec B^{-1/2}\widehat\xi})$,
  the submultiplicativity of $\abs{\cdot}_{\textnormal{F}}$, the previous displayed formula, and the assumption~\cref{D3} yield,
  for all $\widehat\xi,\chi\in\R^d$,
  \begin{equation*}
    \begin{aligned}
      \abs{\Diff_{\widehat\xi}^2\widehat{\vec A}(\widehat\xi)[\chi]}_{\textnormal{F}}
      \leq
      \abs{\vec B^{-1/2}}_{\textnormal{F}}^2\,
      \abs{
        \Diff_\xi^2\vec A(\vec B^{-1/2}\widehat\xi)
        [\vec B^{-1/2}\chi]
      }_{\textnormal{F}}
       & \eqreff*{D3}{\leqpad}
      \frac{\abs{\vec B^{-1/2}}_{\textnormal{F}}^2\,\const{C}{dec}\,\abs{\vec B^{-1/2}\chi}}{(1+\abs{\vec B^{-1/2}\widehat\xi})^2}
      \\
       & \leqpad
      \frac{
        \abs{\vec B^{-1/2}}_{\textnormal{F}}^3
        \max\set{1,\abs{\vec B^{1/2}}_{\textnormal{F}}}^2
        \const{C}{dec}\abs{\chi}
      }{
        (1+\abs{\widehat\xi})^2
      }.
    \end{aligned}
  \end{equation*}
  Hence, $\widehat{\vec A}$ also satisfies~\cref{D3} with constant $\const{\widehat C}{dec}\coloneqq\abs{\vec B^{-1/2}}_{\textnormal{F}}^3 \max\set{1,\abs{\vec B^{1/2}}_{\textnormal{F}}}^2\const{C}{dec}$.

  Starting with $T\in\TT_H$, set $\widehat T\coloneqq\vec B^{-1/2}T$.
  Then, $\widehat T$ is a shape-regular simplex in the affinely transformed triangulation $\widehat{\TT}_H\coloneqq\set{\vec B^{-1/2}K\given K\in\TT_H}$ of $\vec B^{-1/2}\Omega$ with $h_{\widehat T}=\det(\vec B)^{-1/(2d)}h_T$ and shape regularity constant $\widehat{\gamma}$ depending only on $\gamma$ and $\vec{B}$.
  Define, for $\widehat x\in\widehat T$, the transformed functions $\widehat v_H(\widehat x)\coloneqq v_H(\vec B^{1/2}\widehat x)$, $\widehat w_H(\widehat x)\coloneqq w_H(\vec B^{1/2}\widehat x)$, $\widehat f(\widehat x)\coloneqq f(\vec B^{1/2}\widehat x)$ and $\widehat{\vec f}(\widehat x) \coloneqq\vec B^{-1/2}\vec f(\vec B^{1/2}\widehat x)$.
  Then, $\widehat v_H,\widehat w_H\in\PP^p(\widehat T)$.
  Define further the transformed local volume residual $\widehat R_{\widehat T}\colon\PP^p(\widehat T)\to L^2(\widehat T)$, $\widehat s_H\mapsto \widehat f-\div\widehat{\vec f} +\div (\widehat{\vec A}(\nabla\widehat s_H))$.
  The definitions of $\widehat{\vec A}$, $\widehat f$, and $\widehat{\vec f}$ together with the spatial chain rule give $\widehat R_{\widehat T}(\widehat v_H)(\widehat x) =R_T(v_H)(\vec B^{1/2}\widehat x)$ for almost every $\widehat x\in\widehat T$.
  A standard transformation argument thus shows that
  \begin{equation}\label{eq:transformationIdentities}
    \begin{aligned}
      \norm{\widehat f-\div\widehat{\vec f}}_
      {L^{\max\{2,d\}}(\widehat T)}
       & =
      \det(\vec B)^{-1/(2\max\{2,d\})}
      \norm{f-\div_{\TT_0}\vec{f}}_{L^{\max\{2,d\}}(T)},
      \\
      \abs{
        \norm{\widehat R_{\widehat T}(\widehat v_H)}_{L^2(\widehat T)}
        -
        \norm{\widehat R_{\widehat T}(\widehat w_H)}_{L^2(\widehat T)}
      }
       & =
      \det(\vec B)^{-1/4}
      \abs{
        \norm{R_T(v_H)}_{L^2(T)}
        -
        \norm{R_T(w_H)}_{L^2(T)}
      },
      \\
      \norm{\nabla(\widehat v_H-\widehat w_H)}_{L^2(\widehat T)}
       & =
      \det(\vec B)^{-1/4}
      \norm{\vec B^{1/2}\nabla(v_H-w_H)}_{L^2(T)}.
    \end{aligned}
  \end{equation}
  Suppose that~\cref{prop:localStab} holds under~\cref{D2} with $\vec B=\vec I$.
  The proposition then applies to the transformed problem with flux function $\widehat{\vec{A}}$ on $\widehat T\in\widehat{\TT}_H$ and yields a constant $\const{\widehat C}{vol}>0$ depending only on $\widehat\gamma$, $d$, $p$, $\const{\widehat C}{pert}$, $\const{\widehat C}{dec}$, and additionally on $\abs{\vec B^{-1/2}\Omega}$ for $d=1$, such that
  \begin{equation*}
    h_{\widehat T}
    \abs{
      \norm{\widehat R_{\widehat T}(\widehat v_H)}_{L^2(\widehat T)}
      -
      \norm{\widehat R_{\widehat T}(\widehat w_H)}_{L^2(\widehat T)}
    }
    \leq
    \const{\widehat C}{vol}
    \bigl(
    1+\norm{\widehat f-\div\widehat{\vec f}}_
    {L^{\max\{2,d\}}(\widehat T)}
    \bigr)^{1/2}
    \norm{\nabla(\widehat v_H-\widehat w_H)}_{L^2(\widehat T)}.
  \end{equation*}
  The identities~\cref{eq:transformationIdentities} and $h_{\widehat T}=\det(\vec B)^{-1/(2d)}h_T$ together with
  \begin{equation*}
    \norm{\vec B^{1/2}\nabla(v_H-w_H)}_{L^2(T)}\leq\abs{\vec{B}^{1/2}}_{\textnormal{F}}\norm{\nabla(v_H-w_H)}_{L^2(T)}
  \end{equation*}
  allow the estimate to be transferred from $\widehat T$ back to $T$.
  This establishes~\cref{eq:localVolStability} for $\vec A$ on $T\in\TT_H$ with the constant dependencies stated in~\cref{prop:localStab}.

  \emph{Step~2 (reduction to two estimates).}
  By Step~1, it remains to prove~\cref{eq:localVolStability} under~\cref{D2} with $\vec B=\vec I$.
  Henceforth, we suppose that $\vec B=\vec I$ and omit hats from the notation.
  We first show that~\cref{eq:localVolStability} follows from the following two estimates~\crefrange{eq:DAEstimatePrelim}{eq:D2AEstimatePrelim} below.
  To shorten the notation, set $g\coloneqq (f-\div_{\TT_0}\vec f)\vert_T\in L^{\max\{2,d\}}(T)$ for the remainder of the proof.
  Suppose that there exist constants $C_{\textnormal{vol},1},C_{\textnormal{vol},2}>0$ such that, for all $z_H\in\PP^p(T)$,
  \begin{equation}\label{eq:DAEstimatePrelim}
    h_T\abs{\scalarproduct{
        R_T(z_H)
      }{
        \Diff_\xi\vec A(\nabla z_H):
        \Diff^2(v_H-w_H)
      }_{L^2(T)}}
    \leq C_{\textnormal{vol},1}\,\norm{\nabla(v_H-w_H)}_{L^2(T)}\norm{R_T(z_H)}_{L^2(T)},
  \end{equation}
  \begin{equation}\label{eq:D2AEstimatePrelim}
    \begin{aligned}
       & h_T\abs{
        \scalarproduct{R_T(z_H)}{
          \Diff_\xi^2\vec A(\nabla z_H)
          [\nabla(v_H-w_H)]:\Diff^2z_H
        }_{L^2(T)}
      }
      \\
       & \hspace{4em}\leq
      C_{\textnormal{vol},2}\,\norm{\nabla(v_H-w_H)}_{L^2(T)}\bigl( 1+\norm{g}_{L^{\max\{2,d\}}(T)} \bigr)^{1/2}\norm{R_T(z_H)}_{L^2(T)}.
    \end{aligned}
  \end{equation}
  Recall $\sigma_H\colon[0,1]\to\PP^p(T)$, $t\mapsto w_H+t (v_H-w_H)$ from~\cref{lem:FTC} and the identity~\cref{eq:explicitDerivative}.
  Set $\const{C}{vol}\coloneqq C_{\textnormal{vol},1}+C_{\textnormal{vol},2}$.
  For all $t\in(0,1)$ such that $\tfrac{\d}{\d t}\norm{R_T(\sigma_H(t))}_{L^2(T)}$ exists and $\norm{R_T(\sigma_H(t))}_{L^2(T)}>0$, the triangle inequality and the estimates~\cref{eq:DAEstimatePrelim,eq:D2AEstimatePrelim} with $z_H=\sigma_H(t)$ establish that
  \begin{equation}\label{eq:targetEstimate}
    h_T\abs[\Big]{\frac{\d}{\d t}\norm{R_T(\sigma_H(t))}_{L^2(T)}}
    \leq\const{C}{vol}\,\bigl(1+\norm{g}_{L^{\max\{2,d\}}(T)}\bigr)^{1/2}\,\norm{\nabla(v_H-w_H)}_{L^2(T)}.
  \end{equation}
  By~\cref{lem:FTC}, the derivative $\tfrac{\d}{\d t}\norm{R_T(\sigma_H(t))}_{L^2(T)}$ exists for almost every $t\in(0,1)$ and is zero if $\norm{R_T(\sigma_H(t))}_{L^2(T)}=0$.
  Hence, the estimate~\cref{eq:targetEstimate} holds for almost every $t\in(0,1)$.
  Thus, by~\cref{eq:FTC},
  \begin{equation*}
    \begin{aligned}
       & h_T
      \abs[\big]{
        \norm{R_T(v_H)}_{L^2(T)}
        -
        \norm{R_T(w_H)}_{L^2(T)}
      }
      \eqreff{eq:FTC}{\leq}
      h_T
      \int_0^1
      \abs[\Big]{
        \frac{\d}{\d t}
        \norm{R_T(\sigma_H(t))}_{L^2(T)}
      }
      \d{t}                                            \\
       & \hspace{12em}\eqreff{eq:targetEstimate}{\leq}
      \const{C}{vol}\,\bigl(1+\norm{g}_{L^{\max\{2,d\}}(T)}\bigr)^{1/2}
      \norm{\nabla(v_H-w_H)}_{L^2(T)}.
    \end{aligned}
  \end{equation*}
  This establishes~\cref{eq:localVolStability}.
  Thus, it only remains to prove the estimates~\cref{eq:DAEstimatePrelim,eq:D2AEstimatePrelim}.

  \emph{Step~3 (proof of~\cref{eq:DAEstimatePrelim}).}
  The Lipschitz continuity from~\cref{lem:LipA} and the Cauchy--Schwarz inequality in $\R^{d\times d}$ directly imply the pointwise estimate
  \begin{equation*}
    \abs{
      \Diff_\xi\vec A(\nabla z_H):
      \Diff^2(v_H-w_H)
    }
    \leq
    \abs{\Diff_\xi\vec A(\nabla z_H)}_{\textnormal{F}}
    \abs{\Diff^2(v_H-w_H)}_{\textnormal{F}}
    \leq
    \const{C}{Lip}\abs{\Diff^2(v_H-w_H)}_{\textnormal{F}}.
  \end{equation*}
  Hence, the Cauchy--Schwarz inequality in $L^2(T)$
  and the inverse estimate~\cref{eq:inverseGradient} show that
  \begin{equation*}
    \begin{aligned}
      h_T\abs{\scalarproduct{
          R_T( z_H)
        }{
          \Diff_\xi\vec A(\nabla z_H):
          \Diff^2(v_H-w_H)
      }_{L^2(T)}} & \leq
      \const{C}{Lip}\,h_T\norm{\Diff^2(v_H-w_H)}_{L^2(T)}\norm{R_T( z_H)}_{L^2(T)} \\
                  & \eqreff*{eq:inverseGradient}{\leq}
      \const{C}{Lip}\const{C}{inv,2}\norm{\nabla(v_H-w_H)}_{L^2(T)}\norm{R_T( z_H)}_{L^2(T)}.
    \end{aligned}
  \end{equation*}
  This establishes~\cref{eq:DAEstimatePrelim} with $C_{\textnormal{vol},1}\coloneqq\const{C}{Lip}\const{C}{inv,2}$.
  The proof of the more delicate second estimate~\cref{eq:D2AEstimatePrelim} in Step~6 relies on two auxiliary estimates established in Steps~4 and~5 below.

  \emph{Step~4 (first auxiliary estimate).}
  The Cauchy--Schwarz inequality in $\R^{d\times d}$ and the assumption~\cref{D3} imply the pointwise estimate
  \begin{equation}\label{eq:auxEstimPW:step3}
    \begin{aligned}
      \abs{ \Diff_\xi^2\vec{A}(\nabla z_H) [\nabla(v_H-w_H)]:\Diff^2 z_H}
       & \leqpad\abs{ \Diff_\xi^2\vec{A}(\nabla z_H) [\nabla(v_H-w_H)]}_{\textnormal{F}}\abs{\Diff^2 z_H}_{\textnormal{F}}                         \\
       & \eqreff*{D3}{\leqpad} \frac{\const{C}{dec}\abs{\nabla(v_H-w_H)} \abs{\Diff^2 z_H}_{\textnormal{F}} }{ \bigl(1+\abs{\nabla z_H}\bigr)^2 }.
    \end{aligned}
  \end{equation}
  Together with the estimate~\cref{eq:geometric2} from \cref{lem:hessian} and the inverse inequality~\cref{eq:inverseInfinity}, this gives
  \begin{equation}\label{eq:auxEstim:step3}
    \begin{aligned}
       & \norm{
        \Diff_\xi^2\vec{A}(\nabla z_H)
        [\nabla(v_H-w_H)]:\Diff^2 z_H
      }_{L^2(T)}^2
      \leq\const{C}{dec}^2\int_T
      \frac{\abs{\nabla(v_H-w_H)}^2\abs{\Diff^2 z_H}_{\textnormal{F}}^2}
      {\bigl(1+\abs{\nabla z_H}\bigr)^4}
      \d{x}                                                                                                                   \\
       & \qquad\eqreff{eq:geometric2}{\leq}\const{C}{dec}^2\const{C}{Hess,2}\,h_T^{d-2}\norm{\nabla(v_H-w_H)}_{L^\infty(T)}^2
      \bigl(1+\const*{C}{\textnormal{inv},\infty}\,h_T^{1-d/2}
      \norm{\Delta  z_H}_{L^2(T)}\bigr)                                                                                       \\
       & \qquad\eqreff{eq:inverseInfinity}{\leq}
      \const{C}{dec}^2\const{C}{Hess,2}\const*{C}{\textnormal{inv},\infty}^2\,h_T^{-2}\norm{\nabla(v_H-w_H)}_{L^2(T)}^2 \bigl(1+\const*{C}{\textnormal{inv},\infty}\,h_T^{1-d/2} \norm{\Delta  z_H}_{L^2(T)}\bigr).
    \end{aligned}
  \end{equation}
  With $C_1\coloneqq\const{C}{dec}\const{C}{Hess,2}^{1/2}\const*{C}{\textnormal{inv},\infty}$, the Cauchy--Schwarz inequality in $L^2(T)$ thus shows that
  \begin{equation}\label{eq:firstD2AEstimate}
    \begin{aligned}
       & h_T\abs{
        \scalarproduct{R_T( z_H)}
        {\Diff_\xi^2\vec{A}(\nabla z_H)
          [\nabla(v_H-w_H)]:\Diff^2 z_H}_{L^2(T)}
      }                 \\
       & \qquad\leq C_1
      \norm{\nabla(v_H-w_H)}_{L^2(T)}
      \norm{R_T( z_H)}_{L^2(T)}
      \bigl(1+\const*{C}{\textnormal{inv},\infty}\,h_T^{1-d/2}
      \norm{\Delta z_H}_{L^2(T)}\bigr)^{1/2}.
    \end{aligned}
  \end{equation}

  \emph{Step~5 (second auxiliary estimate).}
  The estimate~\cref{eq:firstD2AEstimate} still involves the term $\norm{\Delta z_H}_{L^2(T)}$.
  To control this dependence, a complementary estimate is needed.
  By the chain rule and $g= (f-\div_{\TT_0}\vec f)\vert_T$, the local volume residual decomposes into three contributions as
  \begin{equation}\label{eq:stabLocal:step4:0}
    R_T( z_H) \eqreff{eq:defLocalElementRes}{=} g+\div\bigl(\vec{A}(\nabla z_H)\bigr) = g+\Delta z_H + \bigl(\Diff_\xi\vec{A}(\nabla z_H)-\vec{I}\bigr) :\Diff^2 z_H.
  \end{equation}
  The resulting three contributions to the scalar product are estimated separately.
  First, for the data term in~\cref{eq:stabLocal:step4:0}, the Cauchy--Schwarz inequality in $L^2(T)$ and the estimate~\cref{eq:auxEstim:step3} show that
  \begin{equation}\label{eq:stabLocal:step4:1}
    \begin{aligned}
       & \abs{
        \scalarproduct{g}
        {\Diff_\xi^2\vec{A}(\nabla z_H)
          [\nabla(v_H-w_H)]:\Diff^2 z_H}_{L^2(T)}
      }            \\
       & \quad\leq
      C_1\,h_T^{-1}\norm{g}_{L^2(T)}\norm{\nabla(v_H-w_H)}_{L^2(T)} \bigl(1+\const*{C}{\textnormal{inv},\infty}\,h_T^{1-d/2} \norm{\Delta  z_H}_{L^2(T)}\bigr)^{1/2}.
    \end{aligned}
  \end{equation}
  Second, for the Laplacian term in~\cref{eq:stabLocal:step4:0}, the pointwise estimate~\cref{eq:auxEstimPW:step3}, the estimate~\cref{eq:geometric1} from \cref{lem:hessian}, and the inverse inequality~\cref{eq:inverseInfinity}~yield
  \begin{equation}\label{eq:stabLocal:step4:2}
    \begin{aligned}
       & \abs{
        \scalarproduct{\Delta z_H}{
          \Diff_\xi^2\vec A(\nabla z_H)
          [\nabla(v_H-w_H)]:\Diff^2 z_H
        }_{L^2(T)}
      }
      \\
       & \qquad\eqreff*{eq:auxEstimPW:step3}{\leqpad}
      \const{C}{dec}
      \norm{\Delta z_H}_{L^\infty(T)}
      \norm{\nabla(v_H-w_H)}_{L^\infty(T)}
      \int_T
      \frac{\abs{\Diff^2 z_H}_{\textnormal{F}}}
      {(1+\abs{\nabla z_H})^2}\d{x}
      \\
       & \qquad\eqreff*{eq:geometric1}{\leqpad}
      \const{C}{dec}\const{C}{Hess,1}\,h_T^{d-1}
      \norm{\Delta z_H}_{L^\infty(T)}
      \norm{\nabla(v_H-w_H)}_{L^\infty(T)}
      \\
       & \qquad\eqreff*{eq:inverseInfinity}{\leqpad}
      \const{C}{dec}\const{C}{Hess,1}
      \const*{C}{\textnormal{inv},\infty}^2\,h_T^{-1}
      \norm{\Delta z_H}_{L^2(T)}
      \norm{\nabla(v_H-w_H)}_{L^2(T)}.
    \end{aligned}
  \end{equation}
  Third, for the perturbation term in~\cref{eq:stabLocal:step4:0}, the Cauchy--Schwarz inequality in $\R^{d\times d}$ and the estimate~\cref{eq:decayDA} from \cref{lem:LipA} with $\vec B=\vec I$ imply the pointwise estimate
  \begin{equation*}
    \abs{
      \bigl(\Diff_\xi\vec A(\nabla z_H)-\vec I\bigr)
      :\Diff^2 z_H
    }
    \leq
    \abs{
      \Diff_\xi\vec A(\nabla z_H)-\vec I
    }_{\textnormal{F}}
    \abs{\Diff^2 z_H}_{\textnormal{F}}
    \eqreff{eq:decayDA}{\leq}
    \frac{
      \const{C}{dec}\abs{\Diff^2 z_H}_{\textnormal{F}}
    }{
      1+\abs{\nabla z_H}
    }.
  \end{equation*}
  Together with the pointwise estimate~\cref{eq:auxEstimPW:step3}, the estimate~\cref{eq:geometric2} from \cref{lem:hessian}, and the inverse
  inequality~\cref{eq:inverseInfinity}, the previous displayed formula gives
  \begin{equation}\label{eq:stabLocal:step4:3}
    \begin{aligned}
       & \abs{
        \scalarproduct{
          \bigl(\Diff_\xi\vec A(\nabla z_H)-\vec I\bigr)
          :\Diff^2 z_H
        }{
          \Diff_\xi^2\vec A(\nabla z_H)
          [\nabla(v_H-w_H)]:\Diff^2 z_H
        }_{L^2(T)}
      }
      \\
       & \qquad\leqpad
      \const{C}{dec}
      \int_T
      \frac{\abs{\Diff^2 z_H}_{\textnormal{F}}}
      {1+\abs{\nabla z_H}}
      \abs{
        \Diff_\xi^2\vec A(\nabla z_H)
        [\nabla(v_H-w_H)]:\Diff^2 z_H
      }\d{x}
      \\
       & \qquad\eqreff*{eq:auxEstimPW:step3}{\leqpad}
      \const{C}{dec}^2
      \norm{\nabla(v_H-w_H)}_{L^\infty(T)}
      \int_T
      \frac{\abs{\Diff^2 z_H}_{\textnormal{F}}^2}
      {(1+\abs{\nabla z_H})^3}\d{x}
      \\
       & \qquad\eqreff*{eq:geometric2}{\leqpad}
      \const{C}{dec}^2\const{C}{Hess,2}\,
      h_T^{d-2}\norm{\nabla(v_H-w_H)}_{L^\infty(T)}
      \bigl(
      1+\const*{C}{\textnormal{inv},\infty}\,h_T^{1-d/2}
      \norm{\Delta z_H}_{L^2(T)}
      \bigr)
      \\
       & \qquad\eqreff*{eq:inverseInfinity}{\leqpad}
      \const{C}{dec}^2\const{C}{Hess,2}
      \const*{C}{\textnormal{inv},\infty}\,
      h_T^{-1}\norm{\nabla(v_H-w_H)}_{L^2(T)}
      \bigl(
      h_T^{d/2-1}
      +\const*{C}{\textnormal{inv},\infty}
      \norm{\Delta z_H}_{L^2(T)}
      \bigr).
    \end{aligned}
  \end{equation}
  With $C_2\coloneqq \max\set{
      C_1,\,
      \const{C}{dec}\const*{C}{\textnormal{inv},\infty}^2
      (\const{C}{Hess,1}+\const{C}{dec}\const{C}{Hess,2}),\,
      \const{C}{dec}^2\const{C}{Hess,2}\const*{C}{\textnormal{inv},\infty}
    }$, the identity~\cref{eq:stabLocal:step4:0}, the triangle inequality, and the three estimates~\crefrange{eq:stabLocal:step4:1}{eq:stabLocal:step4:3} prove that
  \begin{equation}\label{eq:secondD2AEstimate}
    \begin{aligned}
       & h_T\abs{
        \scalarproduct{R_T( z_H)}{
          \Diff_\xi^2\vec A(\nabla z_H)
          [\nabla(v_H-w_H)]:\Diff^2 z_H
        }_{L^2(T)}
      }
      \leq
      C_2\norm{\nabla(v_H-w_H)}_{L^2(T)}
      \\
       & \qquad
      \times\Bigl(
      h_T^{d/2-1}+\norm{\Delta z_H}_{L^2(T)}+\norm{g}_{L^2(T)}
      \bigl(
      1+\const*{C}{\textnormal{inv},\infty}\,h_T^{1-d/2}
      \norm{\Delta z_H}_{L^2(T)}
      \bigr)^{1/2}
      \Bigr).
    \end{aligned}
  \end{equation}

  \emph{Step~6 (proof of~\cref{eq:D2AEstimatePrelim} by case distinction).}
  If $\norm{R_T( z_H)}_{L^2(T)}=0$, then the estimate~\cref{eq:D2AEstimatePrelim} follows immediately.
  Thus, we may suppose that $\norm{R_T( z_H)}_{L^2(T)}>0$.
  We distinguish the following two cases by comparing the two terms $\norm{R_T( z_H)}_{L^2(T)}$ and $h_T^{d/2-1}+\norm{g}_{L^2(T)}$.

  \emph{Case 1:}
  Suppose that $\norm{R_T( z_H)}_{L^2(T)} \leq h_T^{d/2-1} +\norm{g}_{L^2(T)}$.
  Then, the estimate~\cref{eq:laplacianEstimate}
  from \cref{lem:laplacianEstimate} with $\vec B=\vec I$ implies
  \begin{equation}\label{eq:compareCases1}
    \norm{\Delta z_H}_{L^2(T)}
    \eqreff{eq:laplacianEstimate}{\leq}
    \norm{R_T( z_H)}_{L^2(T)}
    +\norm{g}_{L^2(T)}
    +\const{C}{res}\,h_T^{d/2-1}
    \leq
    (1+\const{C}{res})h_T^{d/2-1}
    +2\,\norm{g}_{L^2(T)}.
  \end{equation}
  Set $C_3\coloneqq C_1[ 1+\const*{C}{\textnormal{inv},\infty}(2+\const{C}{res}) ]^{1/2}$.
  Hence, the estimates~\cref{eq:firstD2AEstimate,eq:compareCases1} establish that
  \begin{equation*}
    \begin{aligned}
       & h_T\abs{
        \scalarproduct{R_T( z_H)}{
          \Diff_\xi^2\vec A(\nabla z_H)
          [\nabla(v_H-w_H)]:\Diff^2 z_H
        }_{L^2(T)}
      }
      \\
       & \;\eqreff*{eq:firstD2AEstimate}{\leqpad}
      C_1 \norm{\nabla(v_H-w_H)}_{L^2(T)} \bigl(1+\const*{C}{\textnormal{inv},\infty}\,h_T^{1-d/2} \norm{\Delta z_H}_{L^2(T)}\bigr)^{1/2}\norm{R_T( z_H)}_{L^2(T)} \\ &\;\eqreff*{eq:compareCases1}{\leqpad} C_1\norm{\nabla(v_H-w_H)}_{L^2(T)} \bigl( 1+\const*{C}{\textnormal{inv},\infty}(1+\const{C}{res}) +2\const*{C}{\textnormal{inv},\infty}\,h_T^{1-d/2} \norm{g}_{L^2(T)} \bigr)^{1/2}\norm{R_T( z_H)}_{L^2(T)} \\ & \;\leqpad C_3 \norm{\nabla(v_H-w_H)}_{L^2(T)} \bigl( 1+h_T^{1-d/2} \norm{g}_{L^2(T)} \bigr)^{1/2}\norm{R_T( z_H)}_{L^2(T)}.
    \end{aligned}
  \end{equation*}

  \emph{Case 2:}
  Suppose that $\norm{R_T( z_H)}_{L^2(T)} >h_T^{d/2-1}+\norm{g}_{L^2(T)}$.
  Then, the estimate~\cref{eq:laplacianEstimate}
  from \cref{lem:laplacianEstimate} with $\vec B=\vec I$ implies
  \begin{equation*}
    h_T^{d/2-1}+\norm{\Delta z_H}_{L^2(T)}
    \eqreff{eq:laplacianEstimate}{\leq}
    \norm{R_T( z_H)}_{L^2(T)}
    +\norm{g}_{L^2(T)}
    +(1+\const{C}{res})h_T^{d/2-1}
    \leq
    (2+\const{C}{res})
    \norm{R_T( z_H)}_{L^2(T)}.
  \end{equation*}
  Set $C_4\coloneqq1+\const*{C}{\textnormal{inv},\infty}(2+\const{C}{res})$.
  Together with
  $h_T^{d/2-1}<\norm{R_T( z_H)}_{L^2(T)}$,
  this gives
  \begin{equation*}
    \begin{aligned}
      1+\const*{C}{\textnormal{inv},\infty}\,h_T^{1-d/2}
      \norm{\Delta z_H}_{L^2(T)}
       & \leq
      1+\const*{C}{\textnormal{inv},\infty}(2+\const{C}{res})\,
      h_T^{1-d/2}\norm{R_T( z_H)}_{L^2(T)}
      \\
       & <
      C_4 h_T^{1-d/2}\norm{R_T( z_H)}_{L^2(T)}.
    \end{aligned}
  \end{equation*}
  Set $C_5\coloneqq\max\set{ 2+\const{C}{res}, C_4^{1/2} }$.
  The combination of the previous two displayed formulas~yields
  \begin{equation}\label{eq:compareCases2}
    \begin{aligned}
       & h_T^{d/2-1}+\norm{\Delta z_H}_{L^2(T)}
      +\norm{g}_{L^2(T)}
      \bigl(
      1+\const*{C}{\textnormal{inv},\infty}\,h_T^{1-d/2}
      \norm{\Delta z_H}_{L^2(T)}
      \bigr)^{1/2}
      \\
       & \qquad\leq
      (2+\const{C}{res})\norm{R_T( z_H)}_{L^2(T)}+C_4^{1/2}h_T^{(1-d/2)/2}
      \norm{g}_{L^2(T)}
      \norm{R_T( z_H)}_{L^2(T)}^{1/2}
      \\
       & \qquad\leq
      C_5
      \norm{R_T( z_H)}_{L^2(T)}
      \bigl(
      1+h_T^{(1-d/2)/2}
      \norm{g}_{L^2(T)}
      \norm{R_T( z_H)}_{L^2(T)}^{-1/2}
      \bigr).
    \end{aligned}
  \end{equation}
  The assumption of Case~2 further implies
  \begin{equation}\label{eq:compareCases2_2}
    \begin{aligned}
      1+
      \frac{
        h_T^{(1-d/2)/2}\norm{g}_{L^2(T)}
      }{
        \norm{R_T( z_H)}_{L^2(T)}^{1/2}
      }
       & \leq
      1+
      \frac{
        h_T^{(1-d/2)/2}\norm{g}_{L^2(T)}
      }{
        \bigl(h_T^{d/2-1} +\norm{g}_{L^2(T)}\bigr)^{1/2}
      }
      \\
       & =
      1+
      \frac{
        h_T^{1-d/2}\norm{g}_{L^2(T)}
      }{
        \bigl(1 +h_T^{1-d/2}\norm{g}_{L^2(T)}\bigr)^{1/2}
      }
      \leq
      2\bigl(
      1+h_T^{1-d/2}\norm{g}_{L^2(T)}
      \bigr)^{1/2}.
    \end{aligned}
  \end{equation}
  Set $C_6\coloneqq 2C_2C_5$.
  Altogether, the estimates~\cref{eq:secondD2AEstimate,eq:compareCases2,eq:compareCases2_2} prove that
  \begin{equation*}
    \begin{aligned}
       & h_T\abs{
        \scalarproduct{R_T( z_H)}{
          \Diff_\xi^2\vec A(\nabla z_H)
          [\nabla(v_H-w_H)]:\Diff^2 z_H
        }_{L^2(T)}
      }
      \\
       & \eqreff*{eq:secondD2AEstimate}{\leq}\:
      C_2\norm{\nabla(v_H-w_H)}_{L^2(T)} \Bigl( h_T^{d/2-1}+\norm{\Delta z_H}_{L^2(T)}+\norm{g}_{L^2(T)} \bigl( 1+\const*{C}{\textnormal{inv},\infty}\,h_T^{1-d/2} \norm{\Delta z_H}_{L^2(T)} \bigr)^{1/2} \Bigr) \\ &\eqreff*{eq:compareCases2}{\leq}\: C_2C_5\norm{\nabla(v_H-w_H)}_{L^2(T)} \bigl( 1+h_T^{(1-d/2)/2} \norm{g}_{L^2(T)} \norm{R_T( z_H)}_{L^2(T)}^{-1/2} \bigr)\norm{R_T( z_H)}_{L^2(T)}\\ & \eqreff*{eq:compareCases2_2}{\leq}\: C_6\norm{\nabla(v_H-w_H)}_{L^2(T)}\bigl( 1+h_T^{1-d/2}\norm{g}_{L^2(T)} \bigr)^{1/2}\norm{R_T( z_H)}_{L^2(T)}.
    \end{aligned}
  \end{equation*}
  This ends the case distinction.
  With $C_7\coloneqq\max\{C_3,C_6\}$, the combination of both cases gives
  \begin{equation*}
    \begin{aligned}
       & h_T\abs{
        \scalarproduct{R_T( z_H)}{
          \Diff_\xi^2\vec A(\nabla z_H)
          [\nabla(v_H-w_H)]:\Diff^2 z_H
        }_{L^2(T)}
      }
      \\
       & \hspace{8em}\leq
      C_7\norm{\nabla(v_H-w_H)}_{L^2(T)}\bigl( 1+h_T^{1-d/2}\norm{g}_{L^2(T)} \bigr)^{1/2}\norm{R_T( z_H)}_{L^2(T)}.
    \end{aligned}
  \end{equation*}
  Set $C_8\coloneqq1$ for $d\geq2$ and $C_8\coloneqq\abs{\Omega}^{1/2}$ for $d=1$.
  For $d>2$, Hölder's inequality with conjugate exponents $d/2$ and $d/(d-2)$ gives $\norm{\cdot}_{L^2(T)}\leq\abs{T}^{1/2-1/d}\norm{\cdot}_{L^d(T)}=h_T^{d/2-1}\norm{\cdot}_{L^d(T)}$.
  For $d=2$, this holds with equality.
  Together with $h_T^{1/2}\leq\abs{\Omega}^{1/2}$ for $d=1$, this yields $h_T^{1-d/2}\norm{g}_{L^2(T)}\leq C_8\norm{g}_{L^{\max\{2,d\}}(T)}$.
  This estimate together with the previous displayed formula establishes~\cref{eq:D2AEstimatePrelim} with the constant $C_{\textnormal{vol},2}\coloneqq C_7\max\set{1,C_8^{1/2}}$.
  This concludes the proof.
\end{proof}
\subsection{Local stability of the jump residual}\label{subsec:localJump}
This subsection concerns the local stability of the jump residual following the established arguments from~\cite[Proposition~3.3]{CKNS08} and~\cite[Lemma~3.2]{GMZ12}.
The proof requires only the Lipschitz continuity of the flux function~$\vec{A}$.
Since the jump on an interior face involves traces from both neighboring simplices, the local estimate is stated on patches.
For each $T\in\TT_H$ with $\TT_H\in\T$, let $\TT_H[T]$ denote the local patch of $T$ consisting of $T$ and all other simplices in $\TT_H$ that share a $(d-1)$-dimensional face with $T$.
The associated patch subdomain reads
\begin{equation*}
  \Omega_H[T]\coloneqq
  \interior\Bigl(\bigcup_{T'\in\TT_H[T]}
  T'\Bigr) \subseteq\Omega.
\end{equation*}
Although the following result follows from well-known arguments in the literature, we provide it and its proof in full detail for the sake of explicit constant dependencies.
\begin{proposition}[local stability of the jump residual]\label{lem:jumpStability}
  Suppose that the flux function $\vec{A}$ in~\cref{eq:PDE} is Lipschitz continuous with constant $\const{C}{Lip}$ as in~\cref{eq:Lip}.
  Suppose that $\vec f\in[L^2(\Omega)]^d$ satisfies $\div(\vec f\vert_T)\in L^{2}(T)$ and $((\vec{f}\vert_T)\cdot\vec{n}_{\partial T})\vert_{\partial T}\in L^2(\partial T)$ in the sense of normal traces for all $T\in\TT_0$.
  Let $p\in\N$ be an arbitrary polynomial degree.
  Let $\TT_H, \TT_h\in\T$ and $T\in\TT_H\cap\TT_h$.
  Then, there exists a constant $\const{C}{jmp}>0$ such that, for all $v_H\in\XX_H^p$ and $v_h\in\XX_h^p$,
  \begin{equation}\label{eq:JumpStability}
    h_T^{1/2}
    \norm{J_h(v_h)-J_H(v_H)}_{L^2(\partial T\cap\Omega)}
    \leq
    \const{C}{jmp}\,\norm{\nabla(v_h-v_H)}_{L^2(\Omega_H[T]\cap\Omega_h[T])}.
  \end{equation}
  The constant $\const{C}{jmp}$ depends only on the uniform shape regularity constant~$\gamma$ from~\cref{eq:shapeRegular}, the dimension~$d$, the polynomial degree~$p$, and $\const{C}{Lip}$.
\end{proposition}
Since the triangulations $\TT_H$ and $\TT_h$ may be non-nested, the proof of \cref{lem:jumpStability} uses the following geometric lemma, which establishes the existence of a shape-regular simplex on which to apply the inverse trace inequality.
The proof of this lemma is provided in~\cref{sec:appendixA}.
\begin{figure}
  \centering
  \input{figures/commonSimplex/commonTriangle.tex}
  \hfil
  \input{figures/commonSimplex/commonTetrahedra.tex}
  \caption{A simplex $T\in\TT_H\cap\TT_h$ for $d=2$ (left) and $d=3$ (right) with neighboring simplices $T_H'\in\TT_H$ and $T_h'\in\TT_h$ that share the face $E$ with $T$.
    The shape-regular simplex $K_E$ from~\cref{lem:commonSimplex} has face $E$ and is contained in $T_H'\cap T_h'$.
  }
  \label{fig:commonSimplex}
\end{figure}
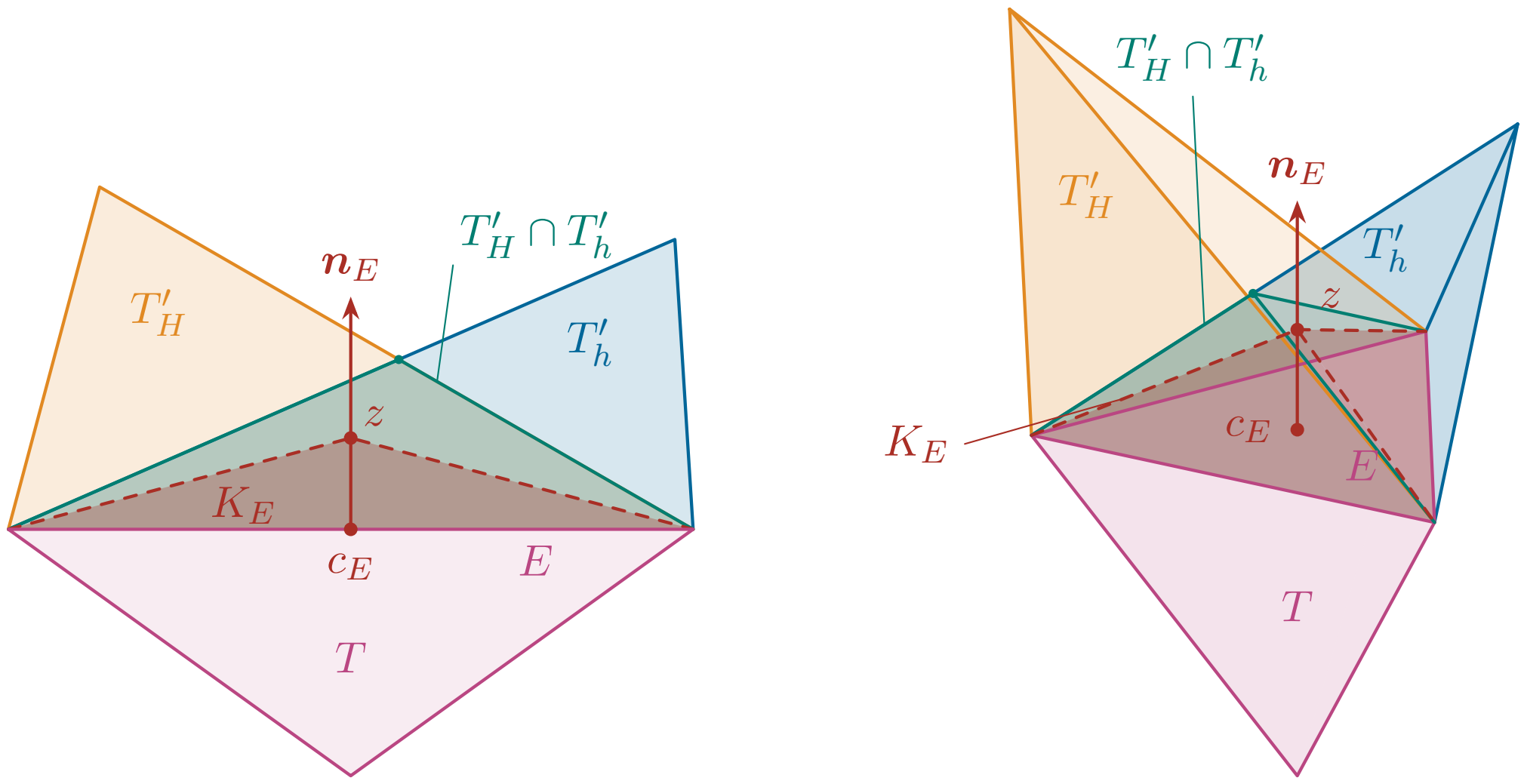
\begin{lemma}\label{lem:commonSimplex}
  Let $\TT_H,\TT_h\in\T$, $T\in\TT_H\cap\TT_h$, and $E$ be an interior $(d-1)$-dimensional face of $T$.
  Denote by $T_H'\in\TT_H\setminus\{T\}$ and $T_h'\in\TT_h\setminus\{T\}$ the neighboring simplices satisfying $T\cap T_H'=E=T\cap T_h'$ (see~\cref{fig:commonSimplex}).
  Then, there exists a simplex $K_E\subset\R^d$ with face $E$ such that
  \begin{equation}\label{eq:propertiesOfKE}
    K_E\subseteq T_H'\cap T_h', \qquad \abs{K_E}\geq\frac{\abs T}{2\gamma^{d+1}}, \qquad\text{and}\qquad \frac{\diam(K_E)}{\abs{K_E}^{1/d}}\leq 2^{1/d}\gamma^{2+1/d}.
  \end{equation}
\end{lemma}
\begin{proof}[Proof of \cref{lem:jumpStability}]
  Let $E$ be an interior $(d-1)$-dimensional face of $T$ and let $T_H'\in\TT_H\setminus\{T\}$ and $T_h'\in\TT_h\setminus\{T\}$ be the neighboring elements satisfying $T\cap T_H'=E=T\cap T_h'$.
  Let $K_E\subseteq T_H'\cap T_h'$ be the simplex with face $E$ from~\cref{lem:commonSimplex}.
  Denote by $\vec n_E^+$ the outward unit normal vector of $T$ on $E$ and by $\vec n_E^-$ the common outward unit normal vector of $T_H'$, $T_h'$, and $K_E$ on $E$.
  By the definition of $J_H(v_H)$ in~\cref{def:jumps}, the contributions involving $\vec f$ cancel in $J_h(v_h)-J_H(v_H)$, so that
  \begin{equation*}
    \bigl(J_h(v_h)-J_H(v_H)\bigr)\vert_E
    =
    \bigl[
      \vec{A}(\nabla v_h\vert_T)
      -
      \vec{A}(\nabla v_H\vert_T)
      \bigr]\cdot\vec n_E^+
    +
    \bigl[
      \vec{A}(\nabla v_h\vert_{K_E})
      -
      \vec{A}(\nabla v_H\vert_{K_E})
      \bigr]\cdot\vec n_{E}^-.
  \end{equation*}
  Together with the Lipschitz continuity~\cref{eq:Lip} of $\vec A$, this shows that
  \begin{equation*}
    h_T\norm{J_h(v_h)-J_H(v_H)}_{L^2(E)}^2
    \leq
    2\const{C}{Lip}^2 h_T
    \bigl(
    \norm{\nabla(v_h-v_H)\vert_T}_{L^2(E)}^2
    +\norm{\nabla(v_h-v_H)\vert_{K_E}}_{L^2(E)}^2
    \bigr).
  \end{equation*}
  The inverse trace inequality~\cref{eq:inverseTrace} for polynomial degree $p-1$ gives, for $K\in\{T,K_E\}$
  \begin{equation*}
    h_T\norm{\nabla(v_h-v_H)\vert_K}_{L^2(E)}^2
    \leq\frac{p(p+d-1)h_T\abs E}{d\abs K}
    \norm{\nabla(v_h-v_H)}_{L^2(K)}^2.
  \end{equation*}
  The shape regularity~\cref{eq:shapeRegular} implies $\abs E\leq\diam(T)^{d-1}\leq\gamma^{d-1}h_T^{d-1}$.
  Together with the volume bound for $K_E$ in~\cref{eq:propertiesOfKE}, this establishes that
  \begin{equation*}
    \frac{h_T\abs E}{\abs T}\leq\gamma^{d-1}
    \quad\text{and}\quad
    \frac{h_T\abs E}{\abs{K_E}}
    \eqreff{eq:propertiesOfKE}{\leq} 2\gamma^{d+1}\frac{h_T\abs E}{\abs T}
    \leq 2\gamma^{2d}.
  \end{equation*}
  Set $\const{C}{jmp}\coloneqq\const{C}{Lip} [2p(p+d-1)d^{-1}\max\{(d+1)\gamma^{d-1},2\gamma^{2d}\}]^{1/2}$.
  Since $K_E\subseteq T_H'\cap T_h'$ and there are at most $d+1$ interior $(d-1)$-dimensional faces of $T$, the previous three displayed formulas~yield
  \begin{equation*}
    h_T
    \norm{J_h(v_h)-J_H(v_H)}_{L^2(\partial T\cap\Omega)}^2
    \leq
    \const{C}{jmp}^2\,
    \norm{\nabla(v_h-v_H)}_{L^2(\Omega_H[T]\cap\Omega_h[T])}^2.
  \end{equation*}
  Taking square roots, this concludes the proof of~\cref{eq:JumpStability}.
\end{proof}
\subsection{Proof of \texorpdfstring{\cref{thm:stab}}{Theorem 1}}\label{subsec:proofMain}
The combination of the stability estimates for the volume and jump residuals from~\cref{prop:localStab,lem:jumpStability} allows us to prove our main result.
\begin{proof}[Proof of \cref{thm:stab}]
  The reverse triangle inequality in $\R^{\#\UU_H}$, the reverse triangle inequality in $\R^{2}$ for each $T\in\UU_H$, and the reverse triangle inequality in $L^2(\partial T\cap\Omega)$ for the jump residual give
  \begin{equation*}
    \begin{aligned}
       & \abs{\eta_h(\UU_H, v_h)-\eta_H(\UU_H,v_H)}^2
      \leq\sum_{T\in\UU_H}\abs{\eta_h(T, v_h)-\eta_H(T,v_H)}^2                                                \\
       & \qquad\leq\sum_{T\in\UU_H}\Bigl(h_T^2\abs[\big]{\norm{R_h(v_h)}_{L^2(T)}-\norm{R_H(v_H)}_{L^2(T)}}^2
      + h_T\norm{J_h(v_h)-J_H(v_H)}_{L^2(\partial T\cap\Omega)}^2\Bigr).
    \end{aligned}
  \end{equation*}
  Since $R_H(v_H)\vert_T=R_T(v_H\vert_T)$ and $R_h(v_h)\vert_T=R_T(v_h\vert_T)$ for every $T\in\UU_H$, \cref{prop:localStab} yields
  \begin{equation*}
    h_T^2\abs[\big]{\norm{R_h(v_h)}_{L^2(T)}-\norm{R_H(v_H)}_{L^2(T)}}^2
    \eqreff{eq:localVolStability}{\leq}
    \const{C}{vol}^2\,\bigl(1+\norm{f-\div_{\TT_0}\vec{f}}_{L^{\max\{2,d\}}(T)}\bigr)
    \norm{\nabla(v_h-v_H)}_{L^2(T)}^2.
  \end{equation*}
  Each element $T\in\TT_H$ belongs to its own local patch $\TT_H[T]$ and to the local patches of at most $d+1$ face neighbors.
  Hence, the patch subdomains $\Omega_H[T]$ have overlap at most $d+2$.
  In particular, the intersections $\Omega_H[T]\cap\Omega_h[T]$ with $T\in\UU_H$ have overlap at most $d+2$.
  The Lipschitz continuity of $\vec{A}$ from~\cref{lem:LipA} allows the application of \cref{lem:jumpStability}.
  Together with the
  previous two displayed formulas, this gives
  \begin{equation*}
    \begin{aligned}
       & \abs{\eta_h(\UU_H,v_h)-\eta_H(\UU_H,v_H)}^2
      \leq
      \sum_{T\in\UU_H}\Bigl(
      \const{C}{vol}^2
      \bigl(1+\norm{f-\div_{\TT_0}\vec{f}}_{L^{\max\{2,d\}}(T)}\bigr)
      \norm{\nabla(v_h-v_H)}_{L^2(T)}^2              \\
       & \hspace{24em}+\const{C}{jmp}^2
      \norm{\nabla(v_h-v_H)}_{L^2(\Omega_H[T]\cap\Omega_h[T])}^2
      \Bigr)                                         \\
       & \hspace{9em}\leq
      \Bigl(
      \const{C}{vol}^2
      \bigl(1+\norm{f-\div_{\TT_0}\vec f}_{L^{\max\{2,d\}}(\Omega)}\bigr)
      +(d+2)\const{C}{jmp}^2
      \Bigr)
      \norm{\nabla(v_h-v_H)}_{L^2(\Omega)}^2.
    \end{aligned}
  \end{equation*}
  Taking square roots, this concludes the proof of~\cref{eq:stab} with constant $\Cstab\coloneqq [\const{C}{vol}^2(1+\norm{f-\div_{\TT_0}\vec f}_{L^{\max\{2,d\}}(\Omega)}) +(d+2)\const{C}{jmp}^2]^{1/2}$.
\end{proof}
\section{Applications to adaptive finite element methods}\label{sec:applications}
\subsection{Examples of admissible nonlinear flux functions}\label{subsec:examplesA}
This subsection presents nonlinear flux functions~$\vec{A}$ that arise in physical models.
In some of these examples, the flux is $\TT_0$-piecewise constant in the spatial variable $x$.
Every flux function presented below satisfies~\crefrange{D1}{D3} in the sense of the following~\cref{rem:piecewiseConstantFlux}.
Each of them also satisfies the strong monotonicity assumption~\cref{D4} from~\cref{subsec:NVB_discretization} below if the model constants in~\cref{subsubsec:solvation,subsubsec:tissue} are chosen suitably.
The verification of these assumptions is left to the reader.
For details of the physical models, we refer to the cited works.
\begin{remark}[piecewise constant dependence of $\vec{A}$ on $x$]\label{rem:piecewiseConstantFlux}
  The stability estimate of~\cref{thm:stab} extends to flux functions $\vec{A}(x,\xi)$ in~\cref{eq:PDE} that are piecewise constant in $x\in\Omega$ with respect to the initial triangulation $\TT_0$.
  More precisely, for each $T\in\TT_0$, the flux function has the form $\vec{A}(x,\xi)=\vec{A}_T(\xi)$ for all $x\in\interior(T)$ and $\xi\in\R^d$, where $\vec{A}_T$ satisfies~\crefrange{D1}{D3}.
  Indeed, the local estimates for the volume and jump residuals in~\cref{prop:localStab,lem:jumpStability} hold with uniform constants obtained from the maxima of the element-wise constants over~$\TT_0$.
  Hence, the proof of~\cref{thm:stab} applies verbatim to such a situation.
\end{remark}
\subsubsection{Magnetostatic fields}
Concus~\cite[eq.~(1)]{Con67} considers a magnetostatic problem of the form~\cref{eq:PDE} with $d=2$ for a scalar component of the magnetic vector potential.
The flux function used in the numerical test~\cite[section~V]{Con67} reads
\begin{equation*}
  \vec A(\xi)=\mu(\abs{\xi}^2)\xi
  \quad\text{with}\quad
  \mu(t)=1+\frac{10^{-4}-1}{1+t}.
\end{equation*}
A related law is discussed in~\cite[Example~2.1]{GMZ12}.
\subsubsection{Stator sheets in electrical motors}\label{subsubsec:motor}
For stator sheets in electrical motors, a reluctivity law in an equation of the form~\cref{eq:PDE} with $d=2$ is found in~\cite[section~7.2]{KN96}; see also~\cite[Example~2.1]{GMZ12}.
Let $\Omega_1\subseteq\Omega$ correspond to the ferromagnetic medium and $\Omega\setminus\Omega_1$ to the other media.
For model constants $0<\alpha<1$ and $\mu_0,\beta>0$, the corresponding flux function reads
\begin{equation*}
  \vec A(x,\xi)=\mu(x,\abs{\xi}^2)\xi
  \quad\text{with}\quad
  \mu(x,t)=
  \begin{cases}
    \mu_0^{-1}
    \Bigl(\alpha+(1-\alpha)\dfrac{t^8}{t^8+\beta}\Bigr),
                & x\in\Omega_1,                \\
    \mu_0^{-1}, & x\in\Omega\setminus\Omega_1.
  \end{cases}
\end{equation*}
\subsubsection{Surface instabilities of ferrofluids}
In simulations of the Rosensweig instability, the magnetic field can be determined by solving a magnetostatic equation as in~\cref{eq:PDE} with $d=3$ for the magnetic potential; see~\cite[eq.~(35)]{RL09}.
Let $\Omega_F\subseteq\Omega$ be the region inside the magnetic fluid and let $\Omega_A\coloneqq\Omega\setminus\Omega_F$ be the region outside it.
For model constants $M_s,\chi_0>0$, the Langevin function and the relative permeability
in~\cite[eqs.~(27) and~(36)]{RL09} lead to the flux~function
\begin{equation*}
  \vec{A}(x,\xi)=\mu(x,\abs{\xi}^2)\xi
  \quad\text{with}\quad
  \mu(x,t)=
  \begin{cases}
    1,       & x\in\Omega_A, \\
    1+\dfrac{M_s}{\sqrt{t}}
    \biggl[
      \coth\biggl(\dfrac{3\chi_0\sqrt{t}}{M_s}\biggr)
      -\dfrac{M_s}{3\chi_0\sqrt{t}}
    \biggr], & x\in\Omega_F.
  \end{cases}
\end{equation*}
\subsubsection{Molecular solvation}\label{subsubsec:solvation}
For the electrostatic analysis of molecular solvation, three dielectric functions are used in a PDE of the form~\cref{eq:PDE} with $d=3$ in~\cite[eqs.~(14)--(16)]{HW12}.
For model constants $\varepsilon_s>\varepsilon_m>0$ and $\alpha,k_B,T>0$, the resulting flux functions are $\vec A(\xi)=\mu(\abs{\xi}^2)\xi$,~where
\begin{equation*}
  \mu(t)=\varepsilon_m+
  \frac{\varepsilon_s-\varepsilon_m}
  {\bigl(1+\alpha t/(2k_BT)\bigr)^n}
  \; \text{ for $n\in\{1,2\}$}
  \quad\text{or}\quad
  \mu(t)=\varepsilon_m+
  \frac{\varepsilon_s-\varepsilon_m}{
    \exp\bigl(\alpha t/(2k_BT)\bigr)}.
\end{equation*}
\subsubsection{Ion hydration}
To compute ion solvation free energies in water, Koehl, Orland, and Delarue use an equation of the form~\cref{eq:PDE} with $d=3$; see~\cite[eq.~(3)]{KOD09}.
Let $\Omega_I\subseteq\Omega$ be the region containing the ion and let $\Omega_S\coloneqq\Omega\setminus\Omega_I$ be the surrounding water.
For model constants $\varepsilon_0,\beta,p_0,a,\const{\lambda}{dip}>0$ and
$s\coloneqq\beta p_0\sqrt{t}$,
the flux function in that equation reads
\begin{equation*}
  \vec A(x,\xi)=\mu(x,\abs{\xi}^2)\xi
  \;\text{ with }\;
  \mu(x,t)=
  \begin{cases}
    \varepsilon_0,
     & x\in\Omega_I, \\
    \displaystyle
    \varepsilon_0+
    \frac{2\beta p_0\const{\lambda}{dip}}{a^3}
    \frac{\sinh(s)s^{-2}(\coth(s)-s^{-1})}
    {1+\const{\lambda}{dip}
      \sinh(s)/s},
     & x\in\Omega_S.
  \end{cases}
\end{equation*}
\subsubsection{Tissue electroporation}\label{subsubsec:tissue}
To model the electric field distribution in tissues during electroporation, an equation of the form~\cref{eq:PDE} with $d=3$ is solved for the electric potential in~\cite[eq.~(1)]{CLS+13}.
For model constants $\sigma_0>0$, $\lambda\ge1$, $0<E_{\textnormal{rev}}<E_{\textnormal{irrev}}$, and a smoothed non-decreasing Heaviside function $H\in C^2(\mathbb R)$ with $H(s)=0$ for $s\le0$ and $H(s)=1$ for $s\ge1$, the flux function for tumor and skin tissue~\cite[Table~1]{CLS+13} is of the form
\begin{equation*}
  \vec A(\xi)=\mu(\abs{\xi}^2)\xi
  \quad\text{with}\quad
  \mu(t)=\sigma_0\Bigl(1+(\lambda-1)\,H\Bigl(\frac{t-E_{\textnormal{rev}}^2}{E_{\textnormal{irrev}}^2-E_{\textnormal{rev}}^2}\Bigr)\Bigr).
\end{equation*}
Muscle tissue, however, requires an anisotropic law, since its conductivity depends on the direction of the muscle fibers~\cite[Table~1]{CLS+13}.
For model constants $\sigma_{0,j}>0$, $\lambda_j\ge1$, and $0<E_{\textnormal{rev},j}<E_{\textnormal{irrev},j}$ for $j=1,2,3$, the flux function is then of the form
\begin{equation*}
  \vec A(\xi)=\diag\bigl(\mu_1(\abs{\xi}^2), \mu_2(\abs{\xi}^2), \mu_3(\abs{\xi}^2)\bigr)\xi
  \quad\text{with}\quad
  \mu_j(t)=\sigma_{0,j}\Bigl(1+(\lambda_j-1)\,H\Bigl(\frac{t-E_{\textnormal{rev},j}^2}{E_{\textnormal{irrev},j}^2-E_{\textnormal{rev},j}^2}\Bigr)\Bigr).
\end{equation*}
Since $(\Diff_\xi\vec A)_{jk}-(\Diff_\xi\vec A)_{kj}=2(\mu_j'-\mu_k')(\abs{\xi}^2)\,\xi_j\xi_k$, the Jacobian $\Diff_\xi\vec A(\xi)$ is non-symmetric for some $\xi\in\mathbb R^3$ whenever $\mu_j-\mu_k$ is non-constant for some $j\neq k$, which is the case for the data in~\cite[Table~1]{CLS+13}.
Hence, in this case $\vec{A}$ has no potential and~\cref{eq:PDE} is not the Euler--Lagrange equation of an energy minimization problem.
\subsection{Newest-vertex bisection and Galerkin discretization}\label{subsec:NVB_discretization}
The AFEM analysis requires certain properties of the refinement strategy.
Throughout the remainder of this paper, we assume that $\T$ is a nested family of conforming triangulations generated from an initial triangulation $\TT_0$ by finitely many steps of newest-vertex bisection (NVB); see, e.g.,~\cite{Mau95,Tra97,Ste08,AFFKP13,DGS26}.
For $\TT_H\in\T$, let $\T(\TT_H)\subseteq\T$ denote the set of all conforming NVB refinements of $\TT_H$.
Given $\MM_H\subseteq\TT_H$, let $\refine(\TT_H,\MM_H)\in\T(\TT_H)$ denote the coarsest triangulation such that $\MM_H \subseteq \TT_H\setminus \refine(\TT_H,\MM_H)$, i.e., at least all marked simplices $T\in\MM_H$ are refined.
Recall that NVB guarantees the uniform shape regularity~\cref{eq:shapeRegular} of $\T$; see, e.g.,~\cite{Ste08}.
Note that the discrete spaces from~\cref{eq:femspace} are nested in the sense that $\TT_h\in\T(\TT_H)$ implies $\XX_H^{p}\subseteq\XX_h^{p}$.

To ensure well-posedness of the weak formulation of~\cref{eq:PDE}, we impose the following additional assumption on the flux function $\vec A$:
\begin{enumerate}[
    font=\upshape,
    label=(D\arabic*),
    start=4
  ]
  \item\label{D4}
    \emph{Strong monotonicity.}
    There exists $\const{C}{stm}>0$ such that
    \begin{equation*}
      \const{C}{stm}\abs{\xi-\chi}^2
      \leq\bigl[\vec{A}(\xi)-\vec{A}(\chi)\bigr]\cdot(\xi-\chi)
      \quad\text{for all $\xi,\chi\in\R^{d}$}.
    \end{equation*}
\end{enumerate}
Under~\cref{D4} and the Lipschitz continuity of $\vec{A}$, the Browder--Minty theorem~\cite[Theorem~26.A]{Zei90} guarantees a unique weak solution $u^\star\in H_0^1(\Omega)$ to~\cref{eq:PDE} satisfying
\begin{equation}\label{eq:weakform}
  \scalarproduct{\vec{A}(\nabla u^\star)}{\nabla v}_{L^2(\Omega)} = \scalarproduct{f}{v}_{L^2(\Omega)}+\scalarproduct{\vec{f}}{\nabla v}_{L^2(\Omega)}
  \quad\text{for all $v\in H_0^1(\Omega)$},
\end{equation}
as well as, for every $\TT_H\in\T$, a unique discrete solution $u^\star_H\in\XX_H^{p}$ to the Galerkin discretization
\begin{equation}\label{eq:weakformDiscrete}
  \scalarproduct{\vec{A}(\nabla u_H^\star)}{\nabla v_H}_{L^2(\Omega)} = \scalarproduct{f}{v_H}_{L^2(\Omega)}+\scalarproduct{\vec{f}}{\nabla v_H}_{L^2(\Omega)}
  \quad\text{for all $v_H\in\XX_H^p$.}
\end{equation}
\subsection{Axioms of adaptivity and relaxed quasi-orthogonality}\label{subsec:axioms}
The following proposition asserts the axioms of adaptivity~\cite{CFPP14} for the Galerkin discretization~\cref{eq:weakformDiscrete} with arbitrary polynomial degree $p\in\N$.
\begin{proposition}[axioms of adaptivity]\label{prop:axioms}
  Let $p\in\N$ be an arbitrary polynomial degree.
  Suppose that the flux function $\vec A$ satisfies~\crefrange{D1}{D4}.
  Suppose that $f\in L^2(\Omega)$ and $\vec f\in[L^2(\Omega)]^d$ satisfy $f\vert_T-\div(\vec f\vert_T)\in L^{\max\{2,d\}}(T)$ and $((\vec{f}\vert_T)\cdot\vec{n}_{\partial T})\vert_{\partial T}\in L^2(\partial T)$ in the sense of normal traces for all $T\in\TT_0$.
  Then, besides the constant $\Cstab$ from \cref{thm:stab}, there exist $\Crel, \Cdrel>0$, and $0<\qred<1$ such that,
  for all $\TT_H\in\T$, all $\TT_h\in\T(\TT_H)$, all $\UU_H\subseteq\TT_H\cap\TT_h$, and all $v_H\in\XX_H^p$ and $v_h\in\XX_h^p$, the residual-based error estimator from~\cref{eq:overallEstimator} satisfies the following properties:
  \begin{enumerate}[
      label=(A\arabic*),
      ref=(A\arabic*),
      start=1,
      font=\upshape
    ]
    \item\label{A1}
      \makebox[3.2cm][l]{\emph{Stability:}}%
      \quad$\displaystyle\abs{\eta_h(\UU_H, v_h)-\eta_H(\UU_H,v_H)}\leq\Cstab\,\norm{\nabla(v_h-v_H)}_{L^2(\Omega)}$.
    \item\label{A2}
      \makebox[3.2cm][l]{\emph{Reduction:}}%
      \quad$\displaystyle\eta_h(\TT_h\setminus\TT_H, v_H)\leq\qred\,\eta_H(\TT_H\setminus\TT_h,v_H)$.
    \item\label{A3}
      \makebox[3.2cm][l]{\emph{Reliability:}}%
      \quad$\displaystyle\norm{\nabla(u^\star-u_H^\star)}_{L^2(\Omega)}\leq\Crel\,\eta_H(u_H^\star)$.
    \item\label{A4}
      \makebox[3.2cm][l]{\emph{Discrete reliability:}}%
      \quad$\displaystyle\norm{\nabla(u_h^\star-u_H^\star)}_{L^2(\Omega)}\leq\Cdrel\,\eta_H(\TT_H\setminus\TT_h, u_H^\star)$.
  \end{enumerate}
  The constant $\Crel$ depends only on the uniform shape regularity constant~$\gamma$ from~\cref{eq:shapeRegular}, the dimension~$d$, and the monotonicity constant $\const{C}{stm}$ from~\cref{D4}, while $\Cdrel$ additionally depends on the polynomial degree~$p$.
  For NVB, reduction~\cref{A2} holds with $\qred\coloneqq 2^{-1/(2d)}$.
\end{proposition}
\begin{proof}[Sketch of proof]
  Stability~\cref{A1} follows from~\cref{thm:stab}.
  Since NVB is a bisection-based refinement rule, each $T\in\TT_h\setminus\TT_H$ with $T\subset T'\in\TT_H\setminus\TT_h$ satisfies $h_T\leq 2^{-1/d}h_{T'}$.
  This implies~\cref{A2} with $\qred=2^{-1/(2d)}$.
  Under~\cref{D4}, reliability~\cref{A3} and discrete reliability~\cref{A4} follow as in the linear case, cf.~\cite[Theorem~2.6]{AO00} and~\cite[Lemma~3.6]{CKNS08}, respectively.
\end{proof}
Quasi-orthogonality properties of the Galerkin solutions play a central role in the convergence analysis of AFEM~\cite{CFPP14}.
Various forms have been developed as substitutes for Pythagorean-type identities; see, e.g.,~\cite{MN05,DK08,CN12,FFP14,BHP17}.
Feischl~\cite{Fei22} introduced a relaxed form for uniformly inf-sup-stable linear problems and showed that it suffices for the framework of~\cite{CFPP14}.
Building on~\cite{Gan26}, the recent work~\cite{FN26} extended this result to a broad class of Petrov--Galerkin discretizations of strongly monotone nonlinear problems.
\begin{proposition}[relaxed quasi-orthogonality~{\cite[Theorem~1 and section~2]{FN26}}]\label{prop:QO}
  Suppose that the flux function $\vec{A}$ is Lipschitz continuous with constant $\const{C}{Lip}$ as in~\cref{eq:Lip} and satisfies~\cref{D4} with constant $\const{C}{stm}$.
  Then, there exist constants $0<\delta\leq 1$ and $\Corth>0$ such that, for any sequence
  $\XX_\ell\subseteq\XX_{\ell+1}\subset H_0^1(\Omega)$ of nested finite-dimensional subspaces, it holds that
  \begin{equation}\label{eq:QO}
    \sum_{j=\ell}^{\ell+n}\norm{\nabla(u_{j+1}^\star-u_{j}^\star)}_{L^2(\Omega)}^2
    \leq\Corth\,(n+1)^{1-\delta}\,\norm{\nabla(u^\star-u_\ell^\star)}_{L^2(\Omega)}^2
    \quad\text{for all $\ell,n\in\N_0$.}
  \end{equation}
  where $u_j^\star\in\XX_j$ are the respective Galerkin solutions to~\cref{eq:weakformDiscrete}.
  The constants $\delta$ and $\Corth$ depend only on $\const{C}{Lip}$ and $\const{C}{stm}$.
  \qed
\end{proposition}
\begin{remark}
  If, additionally, the PDE operator associated with the weak formulation~\cref{eq:weakform} admits an energy structure (as, e.g., required in~\cite{GMZ12,GHPS21,HPSV21,HPW21}), the quasi-orthogonality~\cref{eq:QO} holds with $\delta=1$ and $\Corth=\const{C}{Lip}/\const{C}{stm}$; see, e.g.,~\cite[section~6]{BFMPS25}.
\end{remark}
\subsection{AFEM with iterative solver}\label{subsec:AFEM}
This subsection presents an AFEM and its convergence analysis with rates for higher-order discretizations of the quasilinear PDE~\cref{eq:PDE}.
The axioms of adaptivity in~\cref{prop:axioms} and the relaxed quasi-orthogonality in~\cref{prop:QO} allow us to apply the convergence analysis of~\cite{GHPS21,BFMPS25} to the AFEM with a contractive iterative solver given in~\cref{algorithm} below.
To formulate the algorithm, let $\Phi_H\colon\XX_H^p\to\XX_H^p$ be, for each $\TT_H\in\T$, the iteration map of a uniformly contractive solver for the approximation of the (unavailable) exact discrete solution $u_H^\star\in\XX_H^p$ to~\cref{eq:weakformDiscrete}, i.e., there exists $0<\qctr<1$ such that
\begin{equation}\label{eq:contractiveSolver}
  \norm{\nabla(u_H^\star-\Phi_H(v_H))}_{L^2(\Omega)}
  \leq\qctr\,\norm{\nabla(u_H^\star-v_H)}_{L^2(\Omega)}
  \quad\text{for all $\TT_H\in\T$ and all $v_H\in\XX_H^p$.}
\end{equation}
One example is the Zarantonello iteration with suitable damping; see, e.g.,~\cite[Theorem~25.B]{Zei90}.
\begin{algorithm}[AFEM with iterative solver~{\cite[Algorithm~2]{GHPS21}}]\label{algorithm}
  \leavevmode\\
  \textbf{Input:}
  Initial triangulation $\TT_0$, polynomial degree~$p\in\N$, initial guess $u_0^0\in\XX_0^p$, marking parameter~$0<\theta\leq 1$, marking constant $\Cmark\geq 1$, and solver-stopping parameter $\lambda>0$.
  \\
  \textbf{\textup{Loop:}}
  Iterate the following steps~\crefrange{algorithm:solve}{algorithm:refine} for $\ell=0, 1, 2,\dots$:
  \begin{enumerate}[
      label=(\Roman*),
      ref = {\textup{(\Roman*)}},
      font = \upshape,
      labelindent=0.07em,
      labelsep=0.24em,
      widest=III,
      leftmargin=*
    ]
    \item\label{algorithm:solve}
      \SOLVEESTIMATE\textnormal{:}
      Iterate the following steps~\crefrange{algorithm:solve:i}{algorithm:solve:iii} for $k=1,2,3,\dots$:
      \begin{enumerate}[
          label=(\roman*),
          ref = {\textup{(\roman*)}},
          font = \upshape
        ]
        \item\label{algorithm:solve:i}
          Compute $u_\ell^k\coloneqq\Phi_\ell(u_\ell^{k-1})$ by one step of the iterative solver.
        \item\label{algorithm:solve:ii}
          Compute the refinement indicator $\eta_\ell(T, u_\ell^k)$ from~\cref{eq:estimator} for all $T\in\TT_\ell$.
        \item\label{algorithm:solve:iii}
          If $\norm{\nabla(u_\ell^k-u_\ell^{k-1})}_{L^2(\Omega)}\leq\lambda\eta_\ell(u_\ell^k)$, then set $\kk=\kk[\ell]\coloneqq k$ and terminate the $k$-loop.
      \end{enumerate}
    \item\label{algorithm:mark}
      \MARK\textnormal{:}
      Determine a set $\MM_\ell\subseteq\TT_\ell$ satisfying the Dörfler marking criterion
      \begin{equation*}
        \theta\,\eta_\ell(u_\ell^\kk)^2
        \leq\eta_\ell(\MM_\ell, u_\ell^\kk)^2
        \;\;\text{with}\;\;
        \#\MM_\ell\leq\Cmark\min\set{\#\UU_\ell\given\UU_\ell\subseteq\TT_\ell,\,\theta\,\eta_\ell(u_\ell^\kk)^2
          \leq\eta_\ell(\UU_\ell, u_\ell^\kk)^2}.
      \end{equation*}
    \item\label{algorithm:refine}
      \REFINE\textnormal{:}
      Generate $\TT_{\ell+1}\coloneqq\refine(\TT_\ell,\MM_\ell)$ by NVB and employ nested iteration $u_{\ell+1}^0\coloneqq u_\ell^\kk$.
  \end{enumerate}
  \textbf{\textup{Output:}}
  Sequence of triangulations $\TT_\ell$, discrete approximations $u_\ell^k$, and error estimators~$\eta_\ell(u_\ell^k)$.
\end{algorithm}
The sequential execution of~\cref{algorithm} gives rise to the index set
\begin{equation*}
  \QQ\coloneqq\set{(\ell,k)\in\N_0^2 \given u_\ell^k\in\XX_\ell^p\text{ is defined in \cref{algorithm}}}.
\end{equation*}
For $(\ell,k)\in\QQ$, define the total step counter by $\abs{\ell,k}\coloneqq k+\sum_{\ell'=0}^{\ell-1}(\kk[\ell']+1)$, where $\kk[\ell']$ is the stopping index on level $\ell'$ defined in~\cref{algorithm}\cref{algorithm:solve}\cref{algorithm:solve:iii}.
\begin{theorem}[full R-linear convergence of~\cref{algorithm}~{\cite[Theorem~2]{BFMPS25}}]\label{thm:Lin}
  Let $p\in\N$, $u_0^0\in\XX_0^p$, $0<\theta\leq 1$, $\Cmark\geq 1$, and $\lambda>0$ be arbitrary.
  Then, under the assumptions of \cref{prop:axioms} and for a solver satisfying~\cref{eq:contractiveSolver}, \cref{algorithm} guarantees full R-linear convergence of the quasi-error
  \begin{equation}\label{eq:quasi-error}
    \Hr_\ell^k \coloneqq \eta_\ell(u_\ell^\star)+\norm{\nabla(u_\ell^\star-u_\ell^k)}_{L^2(\Omega)}
    \quad\text{for all $(\ell,k)\in\QQ$,}
  \end{equation}
  i.e., there exist constants $\Clin>0$ and $0<\qlin<1$ such that
  \begin{equation}\label{th:fullrlinear:eq0}
    \Hr_\ell^k\leq\Clin\qlin^{\abs{\ell,k}-\abs{\ell',k'}}\Hr_{\ell'}^{k'}\quad
    \text{for all }(\ell',k'),(\ell,k)\in\QQ\text{ with }\abs{\ell',k'}\leq\abs{\ell,k}.
  \end{equation}
  The constants $\Clin, \qlin$ depend only on $\qctr,\lambda,\theta$, and the constants in~\crefrange{A1}{A4} and~\cref{eq:QO}.
  \qed
\end{theorem}
Recall the standard notion of nonlinear approximation classes~\cite{BDDP02, BDD04, Ste07,CKNS08,CFPP14}.
For $N\in\N_0$, let $\T(N)$ be the finite set of triangulations $\TT\in\T$ with $\#\TT-\#\TT_0\leq N$.
For every $s>0$, define
\begin{equation}\label{def:approxnorm}
  \norm{u^\star}_{\A_{s}}\coloneqq\sup_{N\in\N_0}\bigl[(N+1)^{s}\min_{\TT_{\textnormal{opt}}\in\T(N)}\eta_{\textnormal{opt}}(u_{\textnormal{opt}}^\star)\bigr]\in [0,+\infty],
\end{equation}
where $u_{\textnormal{opt}}^\star\in\XX_{\textnormal{opt}}^p$ is the Galerkin solution to~\cref{eq:weakformDiscrete} on $\TT_{\textnormal{opt}}$.
Thus, $\norm{u^\star}_{\A_{s}}<+\infty$ if and only if the estimator converges at least at algebraic rate $s>0$ along a sequence of optimal meshes.
\begin{theorem}[optimal convergence rates of~\cref{algorithm}~{\cite[Theorem~8]{GHPS21}}]\label{thm:rates}
  Recall the constants $\qctr$ from~\cref{eq:contractiveSolver}, $\Cstab$ from~\cref{A1}, and $\Cdrel$ from~\cref{A4}.
  In addition to the assumptions of \cref{thm:Lin}, suppose that $0<\theta\leq 1$ and $\lambda>0$ satisfy
  \begin{equation*}
    0<\lambda<\frac{1-\qctr}{\qctr\Cstab}\,\theta^{1/2}
    \quad\text{ and }\quad
    0<\biggl[\frac{(1-\qctr)\,\theta^{1/2}+\qctr\Cstab\,\lambda}{(1-\qctr)-\qctr\Cstab\,\lambda}\biggr]^2<\frac{1}{1+\Cstab^2\,\Cdrel^2}<1.
  \end{equation*}
  Then, for all $s>0$, \cref{algorithm} guarantees the existence of constants $\copt,\Copt>0$ satisfying
  \begin{equation*}
    \copt \norm{u^\star}_{\A_s}
    \leq\sup_{(\ell,k)\in\QQ}\bigl(\#\TT_\ell\bigr)^s\Hr_\ell^k
    \leq\sup_{(\ell,k)\in\QQ}\Bigl(\sum_{\substack{(\ell',k')\in\QQ \\\abs{\ell',k'}\leq \abs{\ell,k}}}\#\TT_{\ell'}\Bigr)^s\Hr_\ell^k
    \leq\Copt\max\{\norm{u^\star}_{\A_s}, \Hr_0^0\}.
  \end{equation*}
  The constant $\copt$ depends only on $s$ and the use of NVB refinement in $\R^d$.
  The constant $\Copt$ depends only on $s$, $\#\TT_0$, $\qctr$, $\lambda$, $\theta$, $\Cmark$, the constant in the NVB closure estimate, and the constants in~\crefrange{A1}{A4} and~\cref{eq:QO}.
  \qed
\end{theorem}
\section{Numerical experiments}\label{sec:numerics}
The numerical experiments presented in this section are implemented in \textsc{Matlab} using the software package MooAFEM~\cite{IP23}.
For reproducibility, the source code and all parameter settings are available in the Code Ocean capsule~\cite{BLP26c}.

Motivated by the reluctivity law for stator sheets in electrical motors in \cref{subsubsec:motor}, for a parameter $\kappa>0$ and a constant right-hand side $f_0\in\R$, we seek $u^\star\in H_0^1(\Omega)$ on the L-shaped domain $\Omega=(-1,1)^2\setminus([0,1]\times[-1,0])\subset\R^2$ satisfying
\begin{equation}\label{eq:benchmark}
  -\div(\mu(\abs{\nabla u^\star}^2)\nabla u^\star)=f_0
  \;\:\text{in }\Omega\quad\text{ subject to }\quad
  u^\star = 0\;\:\text{on }\partial\Omega,
  \quad\text{with}\quad
  \mu(t)\coloneqq 1 + \frac{\kappa t^8}{1 + t^8}.
\end{equation}
Elementary calculus (cf.~\cite[Proposition~8.2]{GHPS18}) shows that the corresponding flux function $\vec{A}(\xi)=\mu(\abs{\xi}^2)\xi$ is Lipschitz continuous with $\const{C}{Lip}=1+289\kappa/64$ and satisfies~\cref{D4} with $\const{C}{stm}=1$.
Moreover, the flux function satisfies~\crefrange{D1}{D3} with $\vec{B}=(1+\kappa)\vec{I}$ and $\const{C}{pert}=15^{15/16}\kappa/16$.

All experiments employ \cref{algorithm} with initial guess $u_0^0=0$, Dörfler marking parameter $\theta=0.3$, and solver-stopping parameter $\lambda=0.01$.
The marking step \cref{algorithm}\cref{algorithm:mark} uses the binning-based algorithm from~\cite{Ste07} with $\Cmark=2$.
We employ the damped Newton method as the iterative solver in~\cref{algorithm} with damping parameter~$0.1$.
Since the benchmark problem~\cref{eq:benchmark} admits an energy structure (see, e.g.,~\cite[Proposition~8.2]{GHPS18}), the convergence results of~\cref{thm:Lin,thm:rates} also hold for the damped Newton method; see~\cite{HPW21}.
The resulting linearized systems are solved with \textsc{Matlab}'s built-in direct solver \texttt{mldivide}.

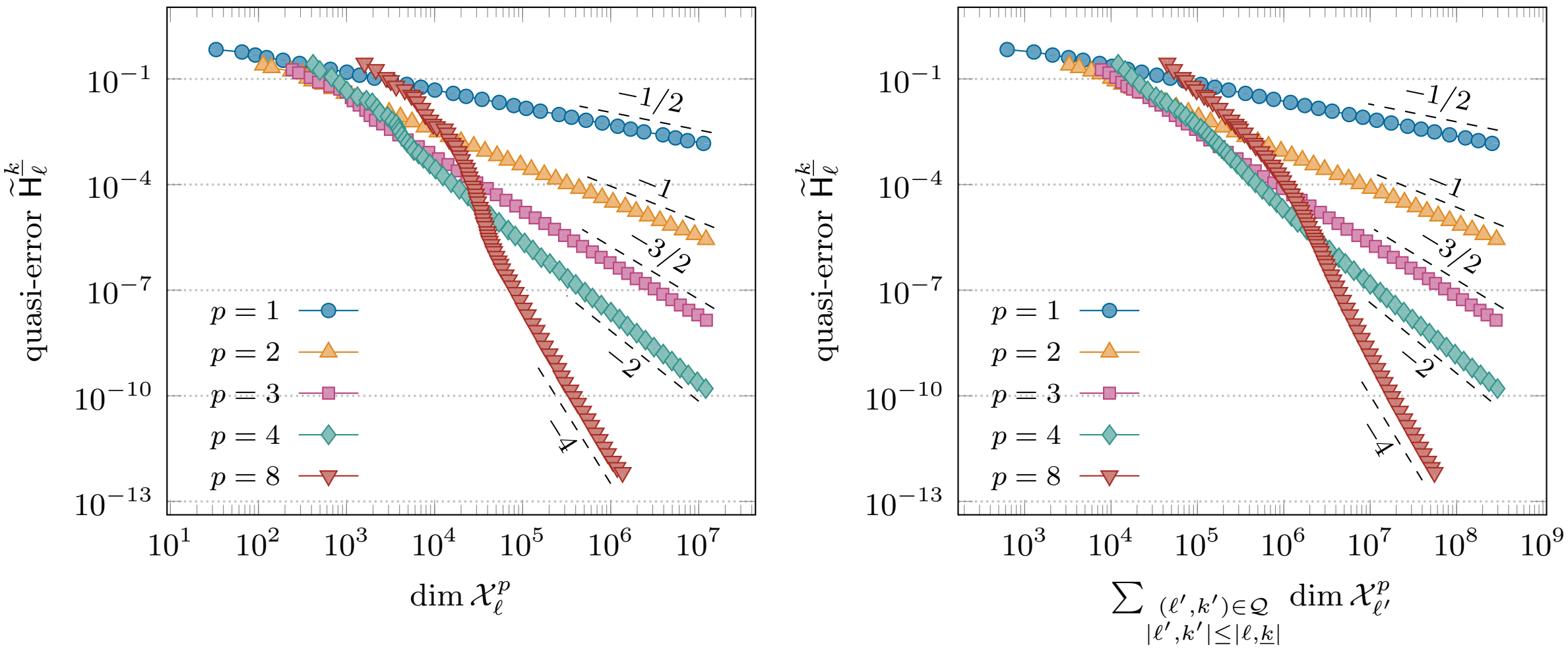
\begin{figure}
  \centering
  \input{figures/pStudy/pStudyNDofs.tex}
  \hfill
  \input{figures/pStudy/pStudyWork.tex}
  \caption{Convergence histories of the computable quasi-error $\widetilde{\Hr}_\ell^\kk$ from~\cref{eq:computableEta} for various polynomial degrees~$p$ in \cref{algorithm} applied to the benchmark problem~\cref{eq:benchmark} with $\kappa=1=f_0$.
  }
  \label{fig:pStudy}
\end{figure}

For $\kappa=1=f_0$ in~\cref{eq:benchmark}, \cref{fig:pStudy} displays convergence histories of the computable quasi-error
\begin{equation}\label{eq:computableEta}
  \widetilde{\Hr}_\ell^k
  \coloneqq
  \eta_\ell(u_\ell^k)+\norm{\nabla(u_\ell^k-u_\ell^{k-1})}_{L^2(\Omega)}
  \quad\text{for all $(\ell,k)\in\QQ$ with $k\geq 1$}.
\end{equation}
Stability~\cref{A1} and the fact that the Newton update controls the linearization error show that $\widetilde{\Hr}_\ell^k$ is an upper bound for the quasi-error $\Hr_\ell^k$ from~\cref{eq:quasi-error} up to a uniform multiplicative constant and thus, by reliability~\cref{A3}, also for the overall error $\norm{\nabla(u^\star-u_\ell^k)}_{L^2(\Omega)}$.
For each polynomial degree $p\in\{1,2,3,4,8\}$, the displayed runs exhibit the optimal convergence rate $-p/2$ with respect to both $\dim\XX_\ell^p$ (left) and a heuristic measure of the cumulative computational cost (right).
Since $\dim\XX_\ell^p$ is equivalent to $\#\TT_\ell$ for fixed $p$, this confirms the theoretical result of \cref{thm:rates}.

\begin{figure}
  \centering
  \input{figures/kappaStudy/kappaStudy.tex}
  \hfill
  \input{figures/f0Study/f0Study.tex}
  \caption{Convergence histories of the computable quasi-error $\widetilde{\Hr}_\ell^\kk$ from~\cref{eq:computableEta} for $p\in\{2,4\}$ in \cref{algorithm} applied to the benchmark problem~\cref{eq:benchmark} with $f_0=1$ and various values of~$\kappa$ (left) and of the normalized quasi-error $\widetilde{\Hr}_\ell^\kk/f_0$ with $\kappa=1$ and various values of~$f_0$ (right).}
  \label{fig:robustness}
\end{figure}
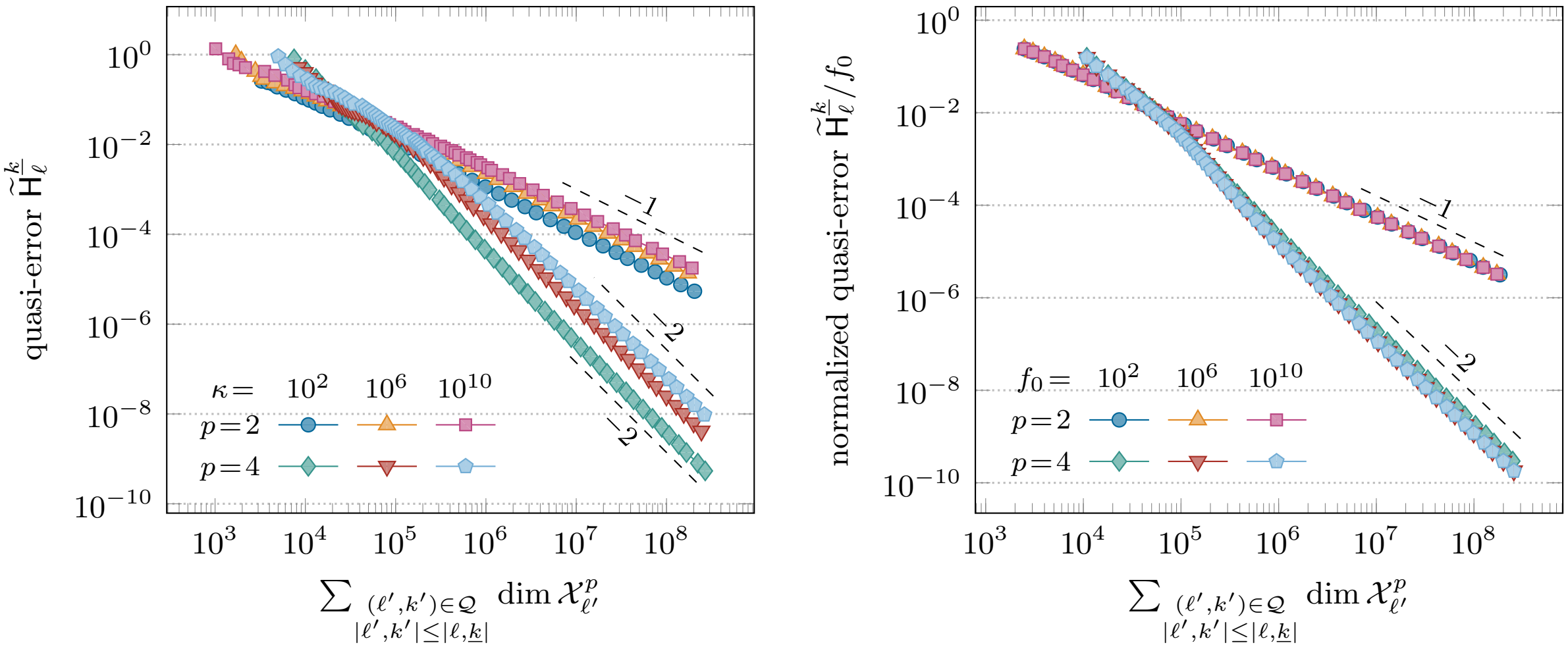

By the proof of \cref{thm:stab}, the stability constant $\Cstab$ in~\cref{A1} depends on the matrix $\vec{B}$ and the constant $\const{C}{pert}$ from~\cref{D2} and grows with $\norm{f-\div_{\TT_0}\vec f}_{L^{\max\{2,d\}}(\Omega)}^{1/2}$.
These quantities thus enter the convergence results in \cref{subsec:AFEM} and could affect the performance of \cref{algorithm}.
\Cref{fig:robustness} displays the convergence histories for $f_0=1$ and $\kappa\in\{10^2,10^6,10^{10}\}$ (left) and for $\kappa=1$ and $f_0\in\{10^2,10^6,10^{10}\}$ (right) in~\cref{eq:benchmark}.
Although $\const{C}{pert}=15^{15/16}\kappa/16$ grows linearly in $\kappa$ and the bound on $\Cstab$ grows like $\abs{f_0}^{1/2}$, the optimal convergence rate is observed for all displayed runs.
Hence, the experiments show some robustness of the convergence rates of \cref{algorithm} with respect to $\const{C}{pert}$, $\vec{B}$, and the data.
\section*{Declaration on the use of generative AI}
The authors endorse the Leiden Declaration on Artificial Intelligence and Mathematics (DOI:~\href{https://doi.org/10.5281/zenodo.20302944}{10.5281/zenodo.20302944}) and take full responsibility for the correctness of the mathematical arguments and results, the accuracy and completeness of the references, and the manuscript as a whole.
During the preparation of this manuscript, the authors used Codex (OpenAI, GPT-5.6 and GPT-6.0) to assist with literature searches, checking intermediate mathematical arguments, and language editing.
  {
    \sloppy
    \printbibliography
  }
%
%
% APPENDIX
\appendix
\crefalias{section}{appendix}
\crefalias{subsection}{appendix}
\section{Proof of \texorpdfstring{\cref{lem:commonSimplex}}{Lemma 11}}\label{sec:appendixA}
\begin{proof}[Proof of \cref{lem:commonSimplex}]
  Denote by $c_E$ the barycenter of $E$ and by $\vec{n}_E$ the unit normal vector on $E$ pointing into $T_H'$ and $T_h'$.
  For $r\coloneqq \abs{T}^{1/d}\gamma^{-d}/2$ and $z\coloneqq c_E+r\vec{n}_E$, define the simplex $K_E\coloneqq\conv(E\cup\set{z})\subset\R^d$ (see~\cref{fig:commonSimplex} for an illustration in $d=2,3$).
  To prove that $K_E\subseteq T_H'\cap T_h'$, let $K\in\set{T_H',T_h'}$ and let $\lambda_0,\dots,\lambda_d$ be the barycentric coordinates in $K$ with $\lambda_0$ associated with the vertex opposite to $E$.
  For $i=0,\dots,d$, let $E_i$ be the $(d-1)$-dimensional face of $K$ opposite to the vertex associated with $\lambda_i$, so that $E_0=E$.
  The identity $\abs{\nabla\lambda_i}=\abs{E_i}/(d\abs{K})$ (see, e.g.,~\cite[Exercise~7.3(i)]{EG21a}), the estimates $\abs{E_i}\leq\diam(K)^{d-1}$ and $\abs{T}^{1/d}\leq\diam(T)$, and the shape regularity~\cref{eq:shapeRegular} show that
  \begin{equation*}
    \abs{\nabla\lambda_i}
    =\frac{\abs{E_i}}{d\abs K}
    \leq\frac{\diam(K)^{d-1}}{d\abs K}
    \eqreff*{eq:shapeRegular}{\leqpad}
    \frac{\gamma^{d-1}}{d\abs K^{1/d}}
    \leq
    \frac{\gamma^{d-1}\diam(T)}{d\abs K^{1/d}\abs T^{1/d}}
    \eqreff*{eq:shapeRegular}{\leqpad}
    \frac{\gamma^d}{d\abs T^{1/d}}
    \quad\text{for all $i=0,\dots,d$.}
  \end{equation*}
  Since $\lambda_i$ is affine and $\lambda_i(c_E)=1/d$ for all $i=1,\dots,d$, the Cauchy--Schwarz inequality in $\R^d$,
  the previous estimate, and the definition $r=\abs{T}^{1/d}\gamma^{-d}/2$ imply
  \begin{equation*}
    \lambda_i(z)
    =\lambda_i(c_E+r\vec{n}_E)
    =\lambda_i(c_E)+r\vec{n}_E\cdot\nabla\lambda_i
    \geq 1/d-r\abs{\nabla\lambda_i}
    \geq 1/d-1/(2d)
    >0
    \quad\text{for all $i=1,\dots,d$.}
  \end{equation*}
  Since $\lambda_0$ is affine, vanishes on $E$, and equals $1$ at the vertex of $K$ opposite to $E$, it is positive in an open half-space containing $\interior(K)$, so $\lambda_0(z)>0$.
  Thus, $\lambda_i(z)>0$ for all $i=0,\dots,d$ and hence $z\in K$.
  The convexity of $K$ implies that $K_E\subseteq K$.
  Since $K\in\set{T_H',T_h'}$ was arbitrary, this proves $K_E\subseteq T_H'\cap T_h'$.
  Moreover, note that the volume formula for a simplex gives $\abs{K_E}=r\abs E/d$ and further shows that $\abs T\leq\abs E\,\diam(T)/d$.
  Together with the definition $r=\abs{T}^{1/d}\gamma^{-d}/2$
  and the shape regularity~\cref{eq:shapeRegular}, this proves the lower bound for $\abs{K_E}$ in~\cref{eq:propertiesOfKE} via
  \begin{equation*}
    \abs{K_E}
    =\frac{r\abs E}{d}
    \geq\frac{r\abs T}{\diam(T)}
    =\frac{\abs{T}^{1/d}\abs T}{2\gamma^d\diam(T)}
    \eqreff{eq:shapeRegular}{\geq}
    \frac{\abs T}{2\gamma^{d+1}}.
  \end{equation*}
  Finally, since $K_E\subseteq T_H'$, the shape regularity~\cref{eq:shapeRegular} implies $\diam(K_E)\leq\diam(T_H')\leq\gamma\abs{T}^{1/d}$.
  Together with the lower bound for $\abs{K_E}$ in~\cref{eq:propertiesOfKE}, this concludes the proof of~\cref{eq:propertiesOfKE}.
\end{proof}
\end{document}

%% file: figures/commonSimplex/commonTriangle.tex
\begin{tikzpicture}[%
    scale=2,%
    thick,%
    line join=round,%
    line cap=round,%
  ]

  \colorlet{elementcolor}{TUmagenta}
  \colorlet{coarsecolor}{TUPlotOrange}
  \colorlet{finecolor}{TUPlotBlue}
  \colorlet{commoncolor}{TUPlotRed}
  \colorlet{intersectioncolor}{TUgreen}

  \tikzset{face/.style={draw=none, fill=elementcolor!20!white, fill opacity=0.5}}
  \tikzset{vertex/.style={circle, fill=commoncolor, inner sep=1.2pt}}
  \tikzset{normal/.style={commoncolor, -{Stealth[length=2mm]}}}

  % The three triangles have the same edge E.
  \coordinate (E1) at (-1.5,0);
  \coordinate (E2) at (1.5,0);
  \coordinate (T) at (0,-1.08);
  \coordinate (TH) at (-1.1,1.50);
  \coordinate (Th) at (1.42,1.27);
  \coordinate (cE) at ($(E1)!0.5!(E2)$);
  \coordinate (z) at ($(cE)+(0,0.40)$);
  \coordinate (intersection) at (intersection of E1--Th and E2--TH);

  \fill[face] (E1) -- (E2) -- (T) -- cycle;
  \fill[finecolor,fill opacity=0.16] (E1) -- (E2) -- (Th) -- cycle;
  \fill[coarsecolor,fill opacity=0.16] (E1) -- (E2) -- (TH) -- cycle;
  \fill[intersectioncolor,fill opacity=0.16]
  (E1) -- (intersection) -- (E2) -- cycle;
  \fill[commoncolor,fill opacity=0.3] (E1) -- (z) -- (E2) -- cycle;

  \draw[finecolor] (E1) -- (Th) -- (E2);
  \draw[coarsecolor] (E1) -- (TH) -- (E2);
  \draw[intersectioncolor] (E1) -- (intersection) -- (E2);
  \draw[commoncolor,dashed] (E1) -- (z) -- (E2);
  \draw[elementcolor] (E1) -- (E2) -- (T) -- cycle;

  \node[elementcolor] at ($(T)!0.48!(cE)$) {\(T\)};
  \node[elementcolor,below] at ($(cE)!0.54!(E2)$) {\(E\)};
  \node[finecolor] at (1.05,0.82) {\(T_h'\)};
  \node[coarsecolor] at (-0.84,0.95) {\(T_H'\)};
  \node[commoncolor] at (-0.47,0.105) {\(K_E\)};

  \draw[intersectioncolor,thin] ($(intersection)!0.13!(E2)$) -- ++(0.7mm,5.1mm)
  node[above right,inner sep=1.5pt] {\(T_H'\cap T_h'\)};
  \node[vertex,fill=intersectioncolor,inner sep=0.8pt] at (intersection) {};
  \draw[normal] (cE) -- ++(0,1.02) node[above] {\(\vec n_E\)};
  \node[vertex,label={[commoncolor]below:\(c_E\)}] at (cE) {};
  \node[vertex,label={[commoncolor,inner sep=1.2pt]above right:\(z\)}] at (z) {};

\end{tikzpicture}

%% file: figures/commonSimplex/commonTetrahedra.tex
\begin{tikzpicture}[%
    scale=2,%
    thick,%
    line join=round,%
    line cap=round,%
  ]

  \tdplotsetmaincoords{66}{28}

  \colorlet{elementcolor}{TUmagenta}
  \colorlet{coarsecolor}{TUPlotOrange}
  \colorlet{finecolor}{TUPlotBlue}
  \colorlet{commoncolor}{TUPlotRed}
  \colorlet{intersectioncolor}{TUgreen}

  \tikzset{face/.style={draw=none, fill=elementcolor!20!white, fill opacity=0.5}}
  \tikzset{vertex/.style={circle, fill=commoncolor, inner sep=1.2pt}}
  \tikzset{normal/.style={commoncolor, -{Stealth[length=2mm]}}}

  \begin{scope}[tdplot_main_coords]

    % The tetrahedra have the same face E in the plane z=0.
    \coordinate (E1) at (-1,-0.6,0);
    \coordinate (E2) at (1,-0.6,0);
    \coordinate (E3) at (0,1.2,0);
    \coordinate (T) at (0,0,-1.66);
    \coordinate (TH) at (-1.30,-0.24,1.84);
    \coordinate (Th) at (1.12,-0.05,1.72);
    \coordinate (cE) at (0,0,0);
    \coordinate (z) at (0,0,0.48);
    % Apex of the full intersection, from the tighter of the two side
    % inequalities for each vertex of E.
    \coordinate (intersection) at (-0.0338602,-0.3493505,0.7838492);

    % Fill faces separately from their edges.
    \fill[face] (E1) -- (E3) -- (T) -- cycle;
    \fill[face] (E2) -- (E3) -- (T) -- cycle;
    \fill[face] (E1) -- (E2) -- (T) -- cycle;
    % Shade the two upper neighbors with translucent faces.
    \fill[finecolor,fill opacity=0.07] (E1) -- (E3) -- (Th) -- cycle;
    \fill[finecolor,fill opacity=0.07] (E2) -- (E3) -- (Th) -- cycle;
    \fill[finecolor,fill opacity=0.16] (E1) -- (E2) -- (Th) -- cycle;
    \fill[coarsecolor,fill opacity=0.07] (E1) -- (E3) -- (TH) -- cycle;
    \fill[coarsecolor,fill opacity=0.07] (E2) -- (E3) -- (TH) -- cycle;
    \fill[coarsecolor,fill opacity=0.16] (E1) -- (E2) -- (TH) -- cycle;

    % Highlight the shared face E.
    \fill[face,fill opacity=0.8] (E1) -- (E2) -- (E3) -- cycle;
    \fill[intersectioncolor,fill opacity=0.16]
    (E1) -- (intersection) -- (E2) -- cycle;
    \fill[intersectioncolor,fill opacity=0.08]
    (E2) -- (intersection) -- (E3) -- cycle;
    \begin{scope}[transparency group, opacity=0.3]
      \fill[commoncolor] (E1) -- (z) -- (E2) -- cycle;
      \fill[commoncolor] (E2) -- (z) -- (E3) -- cycle;
      \fill[commoncolor] (E1) -- (z) -- (E3) -- cycle;
    \end{scope}

    % Solid outlines for the upper neighbors and the shared face.
    \draw[finecolor] (E1) -- (Th) -- (E2) (Th) -- (E3);
    \draw[coarsecolor] (E1) -- (TH) -- (E2) (TH) -- (E3);
    \draw[elementcolor] (E1) -- (E2) -- (T) -- cycle;
    \draw[elementcolor] (E1) -- (E3) -- (E2);
    \draw[intersectioncolor] (E1) -- (intersection) -- (E2)
    (intersection) -- (E3);
    \draw[commoncolor,dashed] (E1) -- (z) -- (E2) (z) -- (E3);

    \node[elementcolor] at ($(T)!0.49!(cE)$) {\(T\)};
    \node[elementcolor,yshift=2pt] at ($(cE)!0.47!(E2)$) {\(E\)};
    \node[finecolor,xshift=2pt] at ($(Th)!0.30!(E1)!0.10!(E2)$) {\(T_h'\)};
    \node[coarsecolor,xshift=3pt] at ($(TH)!0.31!(E1)!0.14!(E2)$) {\(T_H'\)};

    \draw[commoncolor,thin] ($(E1)!0.35!(z)$) -- ++(-7mm,-2mm)
    node[left] {\(K_E\)};
    \draw[intersectioncolor,thin] ($(E1)!0.78!(intersection)$) -- ++(-0.5mm,10mm)
    node[above] {\(T_H'\cap T_h'\)};
    \node[vertex,fill=intersectioncolor,inner sep=0.8pt] at (intersection) {};
    \draw[normal] (cE) -- ++(0,0,1.10) node[above] {\(\vec n_E\)};
    \node[vertex,label={[commoncolor]left:\(c_E\)}] at (cE) {};
    \node[vertex,label={[commoncolor]above right:\(z\)}] at (z) {};

  \end{scope}

\end{tikzpicture}

%% file: figures/pStudy/pStudyNDofs.tex
\begin{tikzpicture}[>=stealth, baseline=(current axis.south)]
  \def\onlyFinalIterates#1{%
    \pgfplotstablegetelem{\coordindex}{case}\of#1%
    \edef\currentCase{\pgfplotsretval}%
    \def\finalCase{R}%
    \ifx\currentCase\finalCase\else\def\pgfmathresult{}\fi%
  }
  % read data
  \pgfplotstableread[col sep=comma]{figures/pStudy/p1_theta30_lambda0.01_delta0.1_kappa1_f1_nDofsMax10000000_linearizationNewton.csv}\poneP
  \pgfplotstableread[col sep=comma]{figures/pStudy/p2_theta30_lambda0.01_delta0.1_kappa1_f1_nDofsMax10000000_linearizationNewton.csv}\ptwoP
  \pgfplotstableread[col sep=comma]{figures/pStudy/p3_theta30_lambda0.01_delta0.1_kappa1_f1_nDofsMax10000000_linearizationNewton.csv}\pthreeP
  \pgfplotstableread[col sep=comma]{figures/pStudy/p4_theta30_lambda0.01_delta0.1_kappa1_f1_nDofsMax10000000_linearizationNewton.csv}\pfourP
  \pgfplotstableread[col sep=comma]{figures/pStudy/p8_theta30_lambda0.01_delta0.1_kappa1_f1_nDofsMax10000000_linearizationNewton.csv}\peightP

  % plot
  \begin{loglogaxis}[%
      width = \convergenceWidth,%
      xlabel = {$\dim\XX_\ell^p$},%
      ylabel = {quasi-error $\widetilde{\Hr}_\ell^\kk$},
      ymajorgrids = true,
      font = \footnotesize,%
      grid style = {%
          densely dotted,%
          semithick%
        },%
    ]

    \addplot+ [marker1, x filter/.code={\onlyFinalIterates{\poneP}}]
    table [x = {nDofs}, y = {Eta}] {\poneP}; \label{poneP}
    \addplot+ [marker2, x filter/.code={\onlyFinalIterates{\ptwoP}}]
    table [x = {nDofs}, y = {Eta}] {\ptwoP}; \label{ptwoP}
    \addplot+ [marker3, x filter/.code={\onlyFinalIterates{\pthreeP}}]
    table [x = {nDofs}, y = {Eta}] {\pthreeP}; \label{pthreeP}
    \addplot+ [marker4, x filter/.code={\onlyFinalIterates{\pfourP}}]
    table [x = {nDofs}, y = {Eta}] {\pfourP}; \label{pfourP}
    \addplot+ [marker5, x filter/.code={\onlyFinalIterates{\peightP}}]
    table [x = {nDofs}, y = {Eta}] {\peightP}; \label{peightP}

    \plotlegend{2e2}{1e-10}{%
      $p=1$ \& \ref*{poneP} \\
      $p=2$ \& \ref*{ptwoP} \\
      $p=3$ \& \ref*{pthreeP} \\
      $p=4$ \& \ref*{pfourP} \\
      $p=8$ \& \ref*{peightP} \\
    }

    \drawSlopeLine{-1/2}{1.4e7}{3e-3}{above}[1.5]
    \drawSlopeLine{-1}{1.5e7}{6e-6}{above}[1.5]
    \drawSlopeLine{-3/2}{1.5e7}{3e-8}{above}[1.5]
    \drawSlopeLine{-2}{1e7}{7e-11}{below}[1.5]
    \drawSlopeLine{-4}{1e6}{3.2e-13}{below}[0.83]

  \end{loglogaxis}
\end{tikzpicture}

%% file: figures/pStudy/pStudyWork.tex
\begin{tikzpicture}[>=stealth, baseline=(current axis.south)]
  \def\onlyFinalIterates#1{%
    \pgfplotstablegetelem{\coordindex}{case}\of#1%
    \edef\currentCase{\pgfplotsretval}%
    \def\finalCase{R}%
    \ifx\currentCase\finalCase\else\def\pgfmathresult{}\fi%
  }
  \pgfplotstableread[col sep=comma]{figures/pStudy/p1_theta30_lambda0.01_delta0.1_kappa1_f1_nDofsMax10000000_linearizationNewton.csv}\poneP
  \pgfplotstableread[col sep=comma]{figures/pStudy/p2_theta30_lambda0.01_delta0.1_kappa1_f1_nDofsMax10000000_linearizationNewton.csv}\ptwoP
  \pgfplotstableread[col sep=comma]{figures/pStudy/p3_theta30_lambda0.01_delta0.1_kappa1_f1_nDofsMax10000000_linearizationNewton.csv}\pthreeP
  \pgfplotstableread[col sep=comma]{figures/pStudy/p4_theta30_lambda0.01_delta0.1_kappa1_f1_nDofsMax10000000_linearizationNewton.csv}\pfourP
  \pgfplotstableread[col sep=comma]{figures/pStudy/p8_theta30_lambda0.01_delta0.1_kappa1_f1_nDofsMax10000000_linearizationNewton.csv}\peightP

  % plot
  \begin{loglogaxis}[%
      width = \convergenceWidth,%
      xlabel = {$\sum_{\substack{(\ell^\prime, k^\prime)\in\mathcal{Q} \\ \lvert \ell^\prime, k^\prime \rvert\leq \lvert \ell, {\underline{k}} \rvert}}\dim\mathcal{X}_{\ell^\prime}^p$},%
      ylabel = {quasi-error $\widetilde{\Hr}_\ell^\kk$},
      ymajorgrids = true,
      font = \footnotesize,%
      grid style = {%
          densely dotted,%
          semithick%
        },%
    ]

    \addplot+ [marker1, x filter/.code={\onlyFinalIterates{\poneP}}]
    table [x = {work}, y = {Eta}] {\poneP}; \label{poneP}
    \addplot+ [marker2, x filter/.code={\onlyFinalIterates{\ptwoP}}]
    table [x = {work}, y = {Eta}] {\ptwoP}; \label{ptwoP}
    \addplot+ [marker3, x filter/.code={\onlyFinalIterates{\pthreeP}}]
    table [x = {work}, y = {Eta}] {\pthreeP}; \label{pthreeP}
    \addplot+ [marker4, x filter/.code={\onlyFinalIterates{\pfourP}}]
    table [x = {work}, y = {Eta}] {\pfourP}; \label{pfourP}
    \addplot+ [marker5, x filter/.code={\onlyFinalIterates{\peightP}}]
    table [x = {work}, y = {Eta}] {\peightP}; \label{peightP}

    \plotlegend{3e3}{1e-10}{%
      $p=1$ \& \ref*{poneP} \\
      $p=2$ \& \ref*{ptwoP} \\
      $p=3$ \& \ref*{pthreeP} \\
      $p=4$ \& \ref*{pfourP} \\
      $p=8$ \& \ref*{peightP} \\
    }

    \drawSlopeLine{-1/2}{3e8}{3.5e-3}{above}[1.5]
    \drawSlopeLine{-1}{3.5e8}{6.5e-6}{above}[1.5]
    \drawSlopeLine{-3/2}{3.5e8}{3e-8}{above}[1.5]
    \drawSlopeLine{-2}{2.5e8}{7e-11}{below}[1.5]
    \drawSlopeLine{-4}{4e7}{4e-13}{below}[0.73]

  \end{loglogaxis}
\end{tikzpicture}

%% file: figures/kappaStudy/kappaStudy.tex
\begin{tikzpicture}[>=stealth]
  \def\onlyFinalIterates#1{%
    \pgfplotstablegetelem{\coordindex}{case}\of#1%
    \edef\currentCase{\pgfplotsretval}%
    \def\finalCase{R}%
    \ifx\currentCase\finalCase\else\def\pgfmathresult{}\fi%
  }
  % read data
  \pgfplotstableread[col sep=comma]{figures/kappaStudy/p2_theta30_lambda0.01_delta0.1_kappa100_f1_nDofsMax10000000_linearizationNewton.csv}\ptwoKhundred
  \pgfplotstableread[col sep=comma]{figures/kappaStudy/p2_theta30_lambda0.01_delta0.1_kappa1e+06_f1_nDofsMax10000000_linearizationNewton.csv}\ptwoKmillion
  \pgfplotstableread[col sep=comma]{figures/kappaStudy/p2_theta30_lambda0.01_delta0.1_kappa1e+10_f1_nDofsMax10000000_linearizationNewton.csv}\ptwoKtenbillion
  \pgfplotstableread[col sep=comma]{figures/kappaStudy/p4_theta30_lambda0.01_delta0.1_kappa100_f1_nDofsMax10000000_linearizationNewton.csv}\pfourKhundred
  \pgfplotstableread[col sep=comma]{figures/kappaStudy/p4_theta30_lambda0.01_delta0.1_kappa1e+06_f1_nDofsMax10000000_linearizationNewton.csv}\pfourKmillion
  \pgfplotstableread[col sep=comma]{figures/kappaStudy/p4_theta30_lambda0.01_delta0.1_kappa1e+10_f1_nDofsMax10000000_linearizationNewton.csv}\pfourKtenbillion

  % plot
  \begin{loglogaxis}[%
      width = \convergenceWidth,%
      xlabel = {$\sum_{\substack{(\ell^\prime, k^\prime)\in\mathcal{Q} \\ \lvert \ell^\prime, k^\prime \rvert\leq \lvert \ell, {\underline{k}} \rvert}}\dim\mathcal{X}_{\ell^\prime}^p$},%
      ylabel = {quasi-error $\widetilde{\Hr}_\ell^\kk$},
      ymajorgrids = true,
      font = \footnotesize,%
      grid style = {%
          densely dotted,%
          semithick%
        },%
    ]

    \addplot+ [marker1, x filter/.code={\onlyFinalIterates{\ptwoKhundred}}]
    table [x = {work}, y = {Eta}] {\ptwoKhundred}; \label{ptwoKhundred}
    \addplot+ [marker2, x filter/.code={\onlyFinalIterates{\ptwoKmillion}}]
    table [x = {work}, y = {Eta}] {\ptwoKmillion}; \label{ptwoKmillion}
    \addplot+ [marker3, x filter/.code={\onlyFinalIterates{\ptwoKtenbillion}}]
    table [x = {work}, y = {Eta}] {\ptwoKtenbillion}; \label{ptwoKtenbillion}
    \addplot+ [marker4, x filter/.code={\onlyFinalIterates{\pfourKhundred}}]
    table [x = {work}, y = {Eta}] {\pfourKhundred}; \label{pfourKhundred}
    \addplot+ [marker5, x filter/.code={\onlyFinalIterates{\pfourKmillion}}]
    table [x = {work}, y = {Eta}] {\pfourKmillion}; \label{pfourKmillion}
    \addplot+ [marker6, x filter/.code={\onlyFinalIterates{\pfourKtenbillion}}]
    table [x = {work}, y = {Eta}] {\pfourKtenbillion}; \label{pfourKtenbillion}

    \plotlegend{3e4}{5e-9}{%
      $\kappa\!=\!$ \& $10^2$ \& $10^6$ \& $10^{10}$ \\
      $p\!=\!2$ \& \ref*{ptwoKhundred} \& \ref*{ptwoKmillion} \& \ref*{ptwoKtenbillion} \\
      $p\!=\!4$ \& \ref*{pfourKhundred} \& \ref*{pfourKmillion} \& \ref*{pfourKtenbillion} \\
    }

    \drawSlopeLine{-1}{2.5e8}{4e-5}{above}[1.55]
    \drawSlopeLine{-2}{2.15e8}{3e-10}{below}[1.45]
    \drawSlopeLine{-2}{3.3e8}{2.5e-8}{above}[1.32]

  \end{loglogaxis}
\end{tikzpicture}

%% file: figures/f0Study/f0Study.tex
\begin{tikzpicture}[>=stealth]
  \def\onlyFinalIterates#1{%
    \pgfplotstablegetelem{\coordindex}{case}\of#1%
    \edef\currentCase{\pgfplotsretval}%
    \def\finalCase{R}%
    \ifx\currentCase\finalCase\else\def\pgfmathresult{}\fi%
  }
  % read data
  \pgfplotstableread[col sep=comma]{figures/f0Study/p2_theta30_lambda0.01_delta0.1_kappa1_f100_nDofsMax10000000_linearizationNewton.csv}\ptwoFhundred
  \pgfplotstableread[col sep=comma]{figures/f0Study/p2_theta30_lambda0.01_delta0.1_kappa1_f1e+06_nDofsMax10000000_linearizationNewton.csv}\ptwoFmillion
  \pgfplotstableread[col sep=comma]{figures/f0Study/p2_theta30_lambda0.01_delta0.1_kappa1_f1e+10_nDofsMax10000000_linearizationNewton.csv}\ptwoFtenbillion
  \pgfplotstableread[col sep=comma]{figures/f0Study/p4_theta30_lambda0.01_delta0.1_kappa1_f100_nDofsMax10000000_linearizationNewton.csv}\pfourFhundred
  \pgfplotstableread[col sep=comma]{figures/f0Study/p4_theta30_lambda0.01_delta0.1_kappa1_f1e+06_nDofsMax10000000_linearizationNewton.csv}\pfourFmillion
  \pgfplotstableread[col sep=comma]{figures/f0Study/p4_theta30_lambda0.01_delta0.1_kappa1_f1e+10_nDofsMax10000000_linearizationNewton.csv}\pfourFtenbillion

  % plot
  \begin{loglogaxis}[%
      width = \convergenceWidth,%
      xlabel = {$\sum_{\substack{(\ell^\prime, k^\prime)\in\mathcal{Q} \\ \lvert \ell^\prime, k^\prime \rvert\leq \lvert \ell, {\underline{k}} \rvert}}\dim\mathcal{X}_{\ell^\prime}^p$},%
      ylabel = {normalized quasi-error $\widetilde{\Hr}_\ell^\kk/f_0$},
      ymajorgrids = true,
      font = \footnotesize,%
      grid style = {%
          densely dotted,%
          semithick%
        },%
    ]

    \addplot+ [marker1, x filter/.code={\onlyFinalIterates{\ptwoFhundred}}]
    table [x = {work}, y expr = {\thisrow{Eta}/100}] {\ptwoFhundred}; \label{ptwoFhundred}
    \addplot+ [marker2, x filter/.code={\onlyFinalIterates{\ptwoFmillion}}]
    table [x = {work}, y expr = {\thisrow{Eta}/1e6}] {\ptwoFmillion}; \label{ptwoFmillion}
    \addplot+ [marker3, x filter/.code={\onlyFinalIterates{\ptwoFtenbillion}}]
    table [x = {work}, y expr = {\thisrow{Eta}/1e10}] {\ptwoFtenbillion}; \label{ptwoFtenbillion}
    \addplot+ [marker4, x filter/.code={\onlyFinalIterates{\pfourFhundred}}]
    table [x = {work}, y expr = {\thisrow{Eta}/100}] {\pfourFhundred}; \label{pfourFhundred}
    \addplot+ [marker5, x filter/.code={\onlyFinalIterates{\pfourFmillion}}]
    table [x = {work}, y expr = {\thisrow{Eta}/1e6}] {\pfourFmillion}; \label{pfourFmillion}
    \addplot+ [marker6, x filter/.code={\onlyFinalIterates{\pfourFtenbillion}}]
    table [x = {work}, y expr = {\thisrow{Eta}/1e10}] {\pfourFtenbillion}; \label{pfourFtenbillion}

    \plotlegend{6e4}{2.3e-9}{%
      $f_0\!=\!$ \& $10^2$ \& $10^6$ \& $10^{10}$ \\
      $p\!=\!2$ \& \ref*{ptwoFhundred} \& \ref*{ptwoFmillion} \& \ref*{ptwoFtenbillion} \\
      $p\!=\!4$ \& \ref*{pfourFhundred} \& \ref*{pfourFmillion} \& \ref*{pfourFtenbillion} \\
    }

    \drawSlopeLine{-1}{2e8}{8e-6}{above}[1.55]
    \drawSlopeLine{-2}{3e8}{9e-10}{above}[1.53]

  \end{loglogaxis}
\end{tikzpicture}